\documentclass[twoside,letterpaper]{article}

\usepackage[preprint]{aistats2027}
\usepackage{amsmath,amssymb,amsthm,mathtools}
\usepackage{xfrac}
\usepackage{algorithm}
\usepackage{algpseudocode}
\usepackage{xparse}
\usepackage{tikz}
\usepackage{xcolor}
\definecolor{mygray}{rgb}{0.6,0.6,0.6}

\usepackage{aliascnt}
\usepackage[colorlinks=true,linkcolor=blue,citecolor=blue,urlcolor=blue]{hyperref}
\usepackage[capitalise,nameinlink,noabbrev]{cleveref}
\crefname{equation}{}{}
\usepackage{enumitem}
\usepackage{microtype}
\usepackage{placeins}
\usepackage{graphicx}
\usepackage{booktabs}

\newcommand{\R}{\mathbb R}
\newcommand{\X}{\mathcal X}

\newcommand{\B}{\mathcal B}

\newcommand{\Wealth}{\operatorname{Wealth}}
\newcommand{\diam}{\operatorname{diam}}
\newcommand{\argmin}{\operatorname*{argmin}}
\newcommand{\argmax}{\operatorname*{argmax}}

\newcommand{\defi}{\coloneqq}
\newcommand{\innp}[2]{\langle #1,#2\rangle}
\newcommand{\norm}[1]{\lVert #1\rVert}
\newcommand{\abs}[1]{\lvert #1\rvert}
\newcommand{\set}[1]{\left\{#1\right\}}
\newcommand{\brac}[1]{\left[#1\right]}
\newcommand{\paren}[1]{\left(#1\right)}

\newcommand{\barx}{\bar x}

\makeatletter
\renewenvironment{proof}[1][\proofname]{\par
  \pushQED{\qed}%
  \normalfont \topsep6\p@\@plus6\p@\relax
  \trivlist
  \item[\hskip\labelsep\bfseries #1\@addpunct{.}]\ignorespaces
}{%
  \popQED\endtrivlist\@endpefalse
}
\makeatother

\theoremstyle{plain}
\newtheorem{theorem}{Theorem}[section]
\newaliascnt{lemma}{theorem}
\newtheorem{lemma}[lemma]{Lemma}
\aliascntresetthe{lemma}
\newaliascnt{fact}{theorem}

\aliascntresetthe{fact}
\newaliascnt{proposition}{theorem}
\newtheorem{proposition}[proposition]{Proposition}
\aliascntresetthe{proposition}
\newaliascnt{corollary}{theorem}

\aliascntresetthe{corollary}
\theoremstyle{definition}
\newaliascnt{assumption}{theorem}
\newtheorem{assumption}[assumption]{Assumption}
\aliascntresetthe{assumption}
\newaliascnt{definition}{theorem}

\aliascntresetthe{definition}
\newaliascnt{remark}{theorem}
\newtheorem{remark}[remark]{Remark}
\aliascntresetthe{remark}
\newaliascnt{example}{theorem}
\newtheorem{example}[example]{Example}
\aliascntresetthe{example}
\usepackage{thm-restate}

\Crefname{algorithm}{Algorithm}{Algorithms}
\crefname{algorithm}{Algorithm}{Algorithms}
\Crefname{line}{Line}{Lines}
\crefname{line}{Line}{Lines}
\crefalias{ALG@line}{line}
\makeatletter
\providecommand*{\theHALG@line}{}
\renewcommand*{\theHALG@line}{\thealgorithm.\arabic{ALG@line}}
\AtBeginDocument{%
  \g@addto@macro\ALG@beginalgorithmic{%
    \def\@currentcounter{ALG@line}%
  }%
}
\makeatother
\Crefname{assumption}{Assumption}{Assumptions}
\crefname{assumption}{Assumption}{Assumptions}
\Crefname{theorem}{Theorem}{Theorems}
\crefname{theorem}{Theorem}{Theorems}
\Crefname{lemma}{Lemma}{Lemmas}
\crefname{lemma}{Lemma}{Lemmas}
\Crefname{fact}{Fact}{Facts}
\crefname{fact}{Fact}{Facts}
\Crefname{proposition}{Proposition}{Propositions}
\crefname{proposition}{Proposition}{Propositions}
\Crefname{corollary}{Corollary}{Corollaries}
\crefname{corollary}{Corollary}{Corollaries}
\Crefname{remark}{Remark}{Remarks}
\crefname{remark}{Remark}{Remarks}
\Crefname{example}{Example}{Examples}
\crefname{example}{Example}{Examples}

\usepackage{algorithm}
\let\STATE\State
\let\FOR\For
\let\ENDFOR\EndFor
\let\WHILE\While
\let\ENDWHILE\EndWhile
\algnewcommand{\lst}{\texttt{lst}}
\algnewcommand{\slst}{\texttt{slst}}
\algnewcommand{\SEND}{\textbf{send}}

\newsavebox{\algleft}
\newsavebox{\algright}

\makeatletter
\newcounter{algorithmicH}%
\let\oldalgorithmic\algorithmic
\renewcommand{\algorithmic}{%
  \stepcounter{algorithmicH}%
  \oldalgorithmic}%
\renewcommand{\theHALG@line}{ALG@line.\thealgorithmicH.\arabic{ALG@line}}
\makeatother



\usepackage[natbib, backend=biber, maxcitenames=3, maxbibnames=99, style=authoryear, hyperref, backref, useprefix=true, uniquename=false, doi=false,url=false,eprint=false]{biblatex} %

\usepackage{csquotes}               %
\bibliography{refs}        %

\DeclareCiteCommand{\cite}
  {\usebibmacro{prenote}}
  {\usebibmacro{citeindex}%
   \printtext[bibhyperref]{\usebibmacro{cite}}}
  {\multicitedelim}
  {\usebibmacro{postnote}}

\DeclareCiteCommand*{\cite}
  {\usebibmacro{prenote}}
  {\usebibmacro{citeindex}%
   \printtext[bibhyperref]{\usebibmacro{citeyear}}}
  {\multicitedelim}
  {\usebibmacro{postnote}}

\DeclareCiteCommand{\parencite}[\mkbibparens]
  {\usebibmacro{prenote}}
  {\usebibmacro{citeindex}%
    \printtext[bibhyperref]{\usebibmacro{cite}}}
  {\multicitedelim}
  {\usebibmacro{postnote}}

\DeclareCiteCommand*{\parencite}[\mkbibparens]
  {\usebibmacro{prenote}}
  {\usebibmacro{citeindex}%
    \printtext[bibhyperref]{\usebibmacro{citeyear}}}
  {\multicitedelim}
  {\usebibmacro{postnote}}

\DeclareCiteCommand{\citeauthor}
  {\usebibmacro{prenote}}
  {\ifciteindex
     {\indexnames{labelname}}
     {}%
   \printtext[bibhyperref]{\printnames{labelname}}}
  {\multicitedelim}
  {\usebibmacro{postnote}}

\DeclareCiteCommand{\footcite}[\mkbibfootnote]
  {\usebibmacro{prenote}}
  {\usebibmacro{citeindex}%
  \printtext[bibhyperref]{ \usebibmacro{cite}}}
  {\multicitedelim}
  {\usebibmacro{postnote}}

\DeclareCiteCommand{\footcitetext}[\mkbibfootnotetext]
  {\usebibmacro{prenote}}
  {\usebibmacro{citeindex}%
   \printtext[bibhyperref]{\usebibmacro{cite}}}
  {\multicitedelim}
  {\usebibmacro{postnote}}

\DeclareCiteCommand{\textcite}
  {\boolfalse{cbx:parens}}
  {\usebibmacro{citeindex}%
   \printtext[bibhyperref]{\usebibmacro{textcite}}}
  {\ifbool{cbx:parens}
     {\bibcloseparen\global\boolfalse{cbx:parens}}
     {}%
   \multicitedelim}
  {\usebibmacro{textcite:postnote}}

\newbibmacro{string+doiurlisbn}[1]{%
  \iffieldundef{doi}{%
    \iffieldundef{url}{%
      \iffieldundef{isbn}{%
        \iffieldundef{issn}{%
          #1%
        }{%
          \href{http://books.google.com/books?vid=ISSN\thefield{issn}}{#1}%
        }%
      }{%
        \href{http://books.google.com/books?vid=ISBN\thefield{isbn}}{#1}%
      }%
    }{%
      \href{\thefield{url}}{#1}%
    }%
  }{%
    \href{https://doi.org/\thefield{doi}}{#1}%
  }%
}

\DeclareFieldFormat{title}{\usebibmacro{string+doiurlisbn}{\mkbibemph{#1}}}
\DeclareFieldFormat[article,incollection,inproceedings]{title}%
    {\usebibmacro{string+doiurlisbn}{#1}}

\input{includes/definitions.tex}
\RenewDocumentCommand{\norm}{m}{\mathopen{\newlink{def:norm}{\lVert}}#1\mathclose{\newlink{def:norm}{\rVert}}}
\renewcommand\nu{\oldnu}

\begin{document}
\twocolumn[
\aistatstitle{The Radiant Dissent of Gradient Descent Methods}
\aistatsauthor{David Martínez-Rubio \And Francesco Orabona}
\aistatsaddress{%
  IMDEA Software Institute,\\ Madrid, Spain \\
  \href{mailto:david.martinezrubio@imdea.org}{david.martinezrubio@imdea.org}
  \And
King Abdullah University of Science \\ and Technology, Saudi Arabia \\
  \href{mailto:francesco@orabona.com}{francesco@orabona.com}}]

\begin{abstract}
    Optimization algorithms are often tailored to the geometric regularity assumed for the objective. However, the most favorable geometry for a problem may be unknown a priori. In this work, we design an accelerated optimization method for convex smooth objectives that adapts to the best of $k$ candidate geometries, up to logarithmic factors, while using only one gradient per iteration. We first design a comparator-adaptive optimistic online linear optimization algorithm for each geometry, of independent interest, that only requires the difference between the loss and a hint to be bounded, as opposed to previous methods requiring both to be bounded. Then, we design an accelerated optimization algorithm that takes $k$ such methods and combines their predictions, along with an accelerated scheme, and matches the fastest accelerated convergence in each geometry, up to a small overhead, a phenomenon that we call \emph{radiant dissent}. For $k=1$, our method is novel and solves an open question in \citep{orabona2023normalized} about obtaining accelerated rates using comparator-adaptive online learning techniques. We further provide an algorithm that adapts to the best among $k$ convergence rates of unaccelerated steepest-descent methods.
\end{abstract}

\section{Introduction}\label{sec:introduction}

First-order optimization methods are a basic tool for solving high-dimensional optimization problems in machine learning and other sciences and applications.  Exploiting the problem's structure in a suitable geometry can substantially reduce the number of gradient evaluations needed to reach a prescribed accuracy. The design of algorithms is often guided by the attempt to exploit the geometry of the problem in order to achieve fast convergence. 

For instance, in machine learning, the full-matrix Adagrad algorithm~\citep{mcmahan2010adaptive,duchi2011adaptive} adapts to be almost as good as if we optimized with the geometrically best preconditioner we could have used for the gradients we observed. The more common diagonal-Adagrad algorithm and Adam~\citep{kingma2015adam} are low-memory per-coordinate versions that have the geometric invariance of performing the same iterates under coordinatewise rescaling of the problem if step sizes are rescaled~\citep{zhuang2022understanding}. 
Shampoo~\citep{gupta2018shampoo} treats each layer's gradient as a matrix and uses accumulated gradient second moments to build separate preconditioners for its rows and columns, adapting the update to correlations in both spaces. The insight that enabled Muon~\citep{jordan2024muon} came from also treating a layer's gradient as a matrix and imposing orthogonality on an average of those, and has been reinterpreted as a method performing some kind of block Frank--Wolfe (FW) update on block spectral norms~\citep{pethick2025training,riabinin2025gluon,sfyraki2025lions}.

For high-dimensional problems, it is common to measure performance based on the number of first-order oracle queries to $f$, where, given a point $x$, we obtain $(f(x), \nabla f(x))$, since computing these quantities represents the algorithms' bottleneck.
In the realm of convex functions, $f:\R^d \to \R$ with an $L_{\norm{\cdot}}$-Lipschitz gradient in some norm $\norm{\cdot}$, optimal worst-case rates of algorithms accessing $f$ via first-order queries greatly depend on the norm. For $p$ norms for instance, the optimal rates are $\bigotilde{L_{\norm{\cdot}_p} R_p^2 /T^2}$ where $T$ is the number of steps and $R_p$ is the $p$-norm initial distance to a minimizer, while $p \in [1, 2]$. The optimal rates are $\bigotilde{L_p R_p^2 /T^{1 + 2 / p}}$ if $p > 2$~\citep{guzman2015lower}. The $\bigotilde{1/T^2}$ rate is achievable whenever we have a strongly convex regularizer in $\norm{\cdot}$. In such convex smooth cases, both steepest descent~\citep{boyd2004convex} with convergence $\bigotilde{1 / T}$ and accelerated gradient methods~\citep{nesterov2005smooth}, can converge at a rate proportional to $L_{\norm{\cdot}}\norm{x_0-x^\ast}^2$, where $L_{\norm{\cdot}}$ is the smoothness constant measured in $\norm{\cdot}$ and $\norm{x_0-x^\ast}^2$ is the initial distance. In high dimensions, different problems have a vast advantage in different geometries, as the following example shows.
\begin{example}[Disparity between norm regularity]
\label{ex:geometry-preferences}
With initial point $x_0=0$ and $\mathbf 1=(1,\dots,1)\in\R^d$, consider
$f(x)=\frac12\norm{x-\mathbf 1}_2^2$ which has a unique minimizer $x^\ast=\mathbf 1$ and Hessian $H = I_d$. For this convex quadratic, the smoothness constant for $\ell_2 $ is its largest Hessian eigenvalue $L_{2}=\lambda_{\max}(H) = 1$, and the one for $\ell_1$ is the largest Hessian diagonal entry $L_{1}=\max_{1\le j\le d}H_{jj} = 1$. Thus, $L_{2}\norm{x^\ast}_2^2=\norm{\mathbf{1}}_2^2=d$ and $L_{1}\norm{x^\ast}_1^2=\norm{\mathbf{1}}_1^2=d^2$.
However, if we consider $f(x)=\frac12\norm{x-e_1}_2^2 +\frac12\bigl(\innp{\mathbf 1}{x}-1\bigr)^2$, for $e_1=(1,0,\ldots,0)$, which has a unique minimizer $x^\ast=e_1$ and Hessian
$I_d+\mathbf 1\mathbf 1^\top$, we have $L_{2}=d+1$ and $L_{1}=2$, so $L_{2}\norm{x^\ast}_2^2=d+1$ and $L_{1}\norm{x^\ast}_1^2=2$.
\end{example}
The example above illustrates that one can obtain significantly faster convergence in high dimensions by means of using the right geometry.

In this work, we tackle the question of obtaining algorithms that converge as fast as the fastest of $k$ rates achievable for different geometries, while only computing one gradient per iteration. The fastest of $k$ rates could be achieved without the latter property by running $k$ algorithms in parallel and comparing their outputs. However, such an approach leads to greater total work and memory usage since it would require computing one gradient for \emph{each method} for each iteration. Our algorithms instead roughly follow the following philosophy: after we evaluate one gradient, we pass it to several schemes that are designed to exploit the regularity of the objective in different geometries, and each suggests a new point to evaluate. However, we take these \emph{dissenting} predictions and aggregate them in a way such that a brilliant phenomenon arises: the overall convergence rate guarantee can be shown to be as fast as the fastest of the guarantees for the $k$ methods,  up to some logarithmic factor, despite not knowing $L_{\norm{\cdot}}$ nor $\norm{x_0 - x^\ast}$ in advance for any of the norms. For this reason, we call the phenomenon and our family of methods \emph{radiant dissent}. 
An analogous phenomenon can be found by using comparator-adaptive algorithms~\citep{orabona2019modern}, as we discuss in the next section. However, smooth optimization lacked proper techniques to aggregate predictions while achieving the fastest of several rates. In fact, it was open how to use comparator-adaptive algorithms in order to achieve near-optimal optimization algorithms in convex smooth settings, as was formulated in \citet{orabona2023normalized}.

\paragraph{Contributions} Our main contributions are summarized below.
\begin{itemize}
 \itemsep0em 
 \item We develop a comparator-adaptive optimistic method for online linear optimization that, for the first time, it only requires predictable bounds on the difference between a loss and a hint.
 \item Using the previous method, we develop an accelerated optimization algorithm with convergence rates at the best of $k$ geometric rates, up to logarithmic factors, using $\bigotilde{T+k}$ gradient queries. For $k=1$, this resolves the open question of \citet{orabona2023normalized} on acceleration using parameter-free online learning.
 \item We also provide a different technique that combines the predictions of $k$ unaccelerated steepest-descent algorithms and attains the best of their guarantees using $T$ first-order queries plus a logarithmic term.
\end{itemize}
We also show empirically, in \cref{sec:experiments}, that our algorithms perform almost as well as the methods tailored to the favorable geometry without knowing that geometry in advance, while methods using the unfavorable geometry perform poorly.

Our new optimistic online learning algorithms use an exponential correction to a natural betting quantity based on the hint, requiring a bound only on the loss-hint difference. Then, our accelerated method runs one of these new optimistic online learning methods per geometry, using a weighted previous gradient as the hint. We combine their predictions to form a single query point for gradient computation, cf. \cref{sec:acceleration}. 
In the acceleration analysis, and due to smoothness in a norm, one step of the algorithm supplies a negative term involving the same gradient differences in the dual norm, without having to make the step norm-specific. This term offsets the regret for our online learning algorithm part, simultaneously in every geometry. A key step is finding valid bounds on the loss-hint difference, which we do by guessing in all norms and then doubling a specific one if the guess turns out invalid, which allows for a subroutine that we can show yields valid bounds after a moderate number of iterations. Finally, we provide an online-to-batch conversion for valid iterates. So, every time a bound is invalid, we restore the states of our online learning algorithms, pretend they did not happen, and we continue with the new bound, using only valid iterates for the conversion to optimization. An interesting detail is that our online learning regret guarantee comes in two parts, depending on the magnitude of the comparator and, for acceleration, we require to be in the case where the comparator is below a certain threshold. We employ loose upper bounds on the initial distance to a minimizer in order to ensure  that our regret guarantee is in such a case. The use of loose bounds only affects the rate via a logarithmic factor, so they can be set to very large numbers without causing a great impact on convergence rates.

Next, we discuss related literature, setting up the context for our techniques.

\subsection{Related work}\label{sec:related-work}

In online learning, \emph{parameter-free} algorithms refer to a class of algorithms that automatically adapt to the norm of the comparator~\citep{orabona2019modern}, as opposed to classical approaches like Follow-The-Regularized-Leader (FTRL)~\citep{Gordon99, AbernethyHR08} that require tuning a hyperparameter to obtain the best regret for a specific comparator norm. Because of this, parameter-free methods are also referred to as \emph{comparator-adaptive} algorithms. There is a strong link between betting techniques and online learning~\citep{orabona2016coinbetting}, giving one route to obtaining parameter-free regret bounds in Hilbert spaces, and more generally in other geometries via black-box reductions~\citep{cutkosky2018blackbox}. 

For simultaneous adaptation across classes in online learning, \citet{foster2017modelselection} developed a multi-scale model-selection framework. %
\citet{cutkosky2019combining} showed that summing
parameter-free predictions can select the best of several regret guarantees, including guarantees for different norms, at an additive origin-regret cost. Our results are inspired by this technique, although they contain a number of new ingredients that make the new result possible. We also add different predictions of online learning algorithms, but require an optimistic algorithm without imposing bounds on gradients or hints, and we combine them with several other optimization techniques. This direction inspired a few methods that combine guarantees by adding predictions \citep[see, e.g.,][]{cutkosky2023mechanic,muppidi2024track}

Optimistic online methods, such as our method in \cref{sec:our_optimistic_OL}, use predictable loss sequences to replace a dependence on loss magnitudes with one on prediction errors~\citep{rakhlin2013optimization}. In this work, if $g_t \in \R^d$ is the vector of a loss in an online linear optimization problem and $h_t \in \R^d$ is the hint, we call \newtarget{def:residual}{$g_t - h_t$} the \residualword{residual}, while the prediction error is $\norm{g_t - h_t}_\ast$ for an appropriate norm $\norm{\cdot}_\ast$. \citet{cutkosky2019combining} shows how to obtain optimistic algorithms for online learning that are run for $T$ steps, but requires bounded $\norm{g_t}_\ast$ and $\norm{h_t}_\ast$ in some $\norm{\cdot}_\ast$, for all $t$. In contrast, our technique only requires the \residualword{residual} to be bounded, that is, an upper bound on $\norm{g_t - h_t}_\ast$, which, to the best of our knowledge, is new for parameter-free algorithms and is of independent interest. %

Connections between acceleration and online learning have been deeply explored. \citet{allenzhu2017linearcoupling} interpreted the optimal method of \citet{nesterov2005smooth} as a combination of an online learning algorithm, such as mirror descent, along with a gradient descent algorithm. \citet{levy2017online} converted adaptive online regret bounds into convex optimization guarantees through gradient rescaling and a weighted averaging for the output.  \citet{joulani2020simpler} combined optimistic online learning with an averaging technique to obtain accelerated rates for smooth objectives.

Classical accelerated methods can be seen as the no-regret dynamics of two online learning algorithms applied to the Fenchel convex-concave game $\min_x \max_y \ \innp{y}{x} - f^\ast(y) = \min_x \ f(x) $, where $f^\ast$ is the Fenchel dual of $f$~\citep{lan2018optimal,wang2018acceleration,wang2021noregret}. We take this route for our algorithm. 
From this point of view, one can classify and reinterpret most accelerated algorithms into two categories, both making players alternate their plays and see the previous move, as opposed to playing their strategies at the same time. The first category corresponds to $x$ playing first using optimism, whereas in the second one $y$ plays first using optimism. Our algorithm can be interpreted as one of the former, where we use our new online learning methods for the $x$ play and a prescient follow-the-leader algorithm for $y$ that has access to its future loss, since it depends on the already played action for $x$ and that has a negative regret guarantee that automatically adapts to all geometries.

\citet{orabona2023normalized} developed a few techniques using normalized gradients that allowed for adaptive unaccelerated optimization in convex smooth problems, and posed the open question of obtaining accelerated optimization algorithms for convex smooth problems in deterministic settings making use of comparator-adaptive online learning techniques. We solve this open question and further utilize the result for our best-of-k-geometries accelerated optimization algorithm. 

Accelerated methods that adapt to problem parameters via other techniques have been developed for stochastic smooth convex optimization with loose bounds on initial distance and noise magnitude~\citep{kreisler2024accelerated}. See also \citet{ji2026stochastic}.

For convex smooth objectives, algorithms typically adapt to the unknown smoothness constant by backtracking, which goes back to \citet{armijo1966minimization}, see also \citet{nocedal2006numerical}. 

\section{Setting and preliminaries}\label{sec:setting}

Let $\newtarget{def:Iset}{\Iset}:=\{1,\ldots,k\}$ index a finite collection of norms $\newtarget{def:norm}{\norm{\cdot}_i}$ on $\newtarget{def:R}{\R}^{\newtarget{def:dimension}{\Dim}}$, with dual norms $\norm{y}_{i,*} := \sup_{\norm{x}_i \leq 1} \ \innp{y}{x}$. For $f: \R^d \to \R$, define the Fenchel conjugate as $f^*(\theta):=\sup_{x \in \R^d} \ \langle \theta,x\rangle -f(x)$. 
A function $\Phi:\R^d \to \R$ is said to be $\mu$-strongly convex in a norm $\norm{\cdot}$ if, for all $x, y \in \R^d$ and all $\lambda\in[0,1]$:
\[
\Phi\bigl((1-\lambda)x+\lambda y\bigr)
{\le}
(1-\lambda)\Phi(x)+\lambda\Phi(y)
-\frac{\mu}{2}\lambda(1-\lambda)\|x-y\|^2.
\]
We use $a \vee b$ for $\max\{a, b\}$.
Throughout, we will make the following assumption. 

\begin{assumption}[Convexity and simultaneous smoothness]
\label{ass:smoothness}
    The objective $f:\R^d\to\R$ is convex and differentiable, and it is minimized at $x^\ast$. Let $\{\norm{\cdot}_i\}_{i=1}^{k}$ be a collection of norms. We assume $f$ is $L_i$-smooth with respect to
    $\norm{\cdot}_i$. That is, for every $x, y \in \R^d$ and $i\in[k]$:
\begin{equation}\label{eq:smoothness}
\begin{aligned}
    f(y)&\le f(x)+\innp{\nabla f(x)}{y-x} +\frac{L_i}{2}\norm{y-x}^2_i.
\end{aligned}
\end{equation}
    Equivalently, $\norm{\nabla f(x) - \nabla f(y)}_{i,\ast} \leq L_i\norm{x-y}_i$, $\forall x, y$.
\end{assumption}

See \citet{nesterov1998introductory} for the equivalence.
The assumption is mild, as smoothness with respect to one norm implies smoothness with respect to any other norm for \emph{some} finite smoothness constant, by norm equivalence. Importantly, the smoothness constant could be very low for some specific geometries. Besides, convergence rates of optimization algorithms for convex smooth optimization are proportional to $L_i \norm{x_0-x^\ast}_i^2$, and the initial distance measured with each norm can also differ drastically as we showed in \cref{ex:geometry-preferences}. We want to adapt to the best of these quantities without prior knowledge of their magnitude.

The last condition of \cref{ass:smoothness} is also equivalent to the objective's Fenchel dual $f^*$ being $1/L_i$-strongly convex with respect to the dual norm $\norm{\cdot}_{i, \ast}$ on the relevant dual domain~\citep{kakade2009duality}. We denote the initial point by $\newtarget{def:xinit}{\xinit}$, which we often assume without loss of generality to be $0$.

In the next section, we present our unaccelerated results, which allow a general finite norm family. Our main result consists of an accelerated algorithm. Acceleration with $O(1 / T^2)$ rates in convex smooth optimization often relies on strongly convex regularizers.
Our accelerated results make use of a $1$-strongly convex regularizer for each of the $\norm{\cdot}_i$ norms. As an example, for $\norm{\cdot}_{\pidx{i}}$ with $\pidx{i}\in(1,2]$, we have $u\mapsto\norm{u}^2_{\pidx{i}}/(2(\pidx{i}-1))$ is $1$-strongly convex in the corresponding norm $\norm{\cdot}_{\pidx{i}}$ \citep{ball2002sharp}. For $\norm{\cdot}_1$ and dimension $d\ge 3$, we have that $u \mapsto e^2\log(d)\norm{u}_{\hat{p}}^2 / 2$ is $1$-strongly convex in $\norm{\cdot}_1$ for $\hat{p}=1+ 1/\log d$~\citep{Gentile03}.

In an online learning game with action set $\X$, at each round $t$ the learner chooses $x_t\in\X$, then observes a loss function $\ell_t:\X\to\R$ and incurs loss $\ell_t(x_t)$. Its regret with respect to an action $u\in\X$ is defined as
\[
  \newtarget{def:Reg}{\operatorname{Reg}}_T(u)\defi
  \sum_{t=1}^T\paren{\ell_t(x_t)-\ell_t(u)}.
\]
We use $\Reg_T\defi\sup_{u\in\X}\Reg_T(u)$ for the regret with respect to the best fixed action in hindsight, assuming it to be finite.

There are at least two known optimization methods that present adaptivity with respect to several geometries. We overview these results here for context, since the latter one was not written explicitly in the literature. The adaptivity techniques for these and our methods are very different. 

It is well-known that the Frank-Wolfe (FW) algorithm with the so-called open-loop step sizes automatically satisfies geometric adaptivity \citep{braun2025conditional}, in the following sense.

\begin{remark}[Frank-Wolfe Adaptivity]
    Let $\X$ be compact and convex, let $f$ satisfy \cref{ass:smoothness}, and write $D_i\defi\max_{x,y\in\X} \ \norm{x-y}_i$. The Frank-Wolfe (FW) update $x_{t+1}\gets\frac{t}{t+2}x_t+\frac{2}{t+2}s_t$, where $s_t\in\argmin_{s\in\X} \ \innp{\nabla f(x_t)}{s}$ enjoys the rate
\[
    \Obj(x_T)- \min_{x \in X}\ \Obj(x)=O\!\left(\frac1T\min_{i\in\Iset}\Lsmooth{i}D_i^2\right).
\]
    See \citet{jaggi2013revisiting} for a proof of the norm-independent Frank-Wolfe rate. In fact, FW adapts simultaneously to any geometry, not just to a finite set. It is also an affine invariant method. With the standard best-iterate Frank-Wolfe-gap output, there is also a corresponding primal-dual certificate that has the same dependence up to logarithmic factors and also enjoys norm adaptivity, see \citet{jaggi2013revisiting}.
\end{remark}

The online learning results in \citet[Theorem 2]{cutkosky2019combining} can be easily turned into an optimization algorithm that adapts to several norms for convex \emph{Lipschitz} optimization after the classical online-to-batch conversion, as we present below. 
We provide the details of the proof for convenience, since this implication at our scale cannot be directly found in the paper. Our main results on accelerated optimization for smooth objectives are inspired by this direction, but they do not follow from a reduction to online learning and required the development of several new techniques.

\begin{proposition}[Best-of-$\ell_p$ Lipschitz optimization]
\label{prop:lipschitz-best-of-lp}\linktoproof{prop:lipschitz-best-of-lp}
Let $d\ge2$, and let $f:\R^d\to\R$ be convex with a minimizer at $x^\ast$, such that \( \abs{f(x)-f(y)}\le G_p\norm{x-y}_p \) for all $x,y\in\R^d$ and all $p\in[1, 2]$. Let $x_0\in\R^d$ be an initial point, and $\delta>0$. There is an algorithm that returns $\bar x_T$ after $T$ subgradient queries, satisfying 
\[
  f(\bar x_T)-f(x^\ast)
    \le \widetilde{O} \!\left( \delta {+}\inf_{p\in(1,2]}\left(\frac{G_p}{\sqrt{T}}{+}\frac{G_2}{T}\right)\frac{\norm{x_0-x^\ast}_p}{\sqrt{p-1}}\right).
\]
\end{proposition}
The $\bigotilde{\cdot}$ notation above omits a dependence on $\log\frac{1}{\delta}$ and other logarithmic factors. Note that by norm comparisons, assuming minimal Lipschitz constants, it is always $G_p \leq G_2$, so regarding the Lipschitz condition above, it is enough to assume it for $\norm{\cdot}_2$. Further, it can be that $G_p \ll G_2$ in high dimensions.

The rest of the paper is organized as follows. \cref{sec:unaccelerated} presents our unaccelerated algorithm combining the prediction of $k$ steepest descent algorithms.
\cref{sec:our_optimistic_OL} presents our optimistic online linear optimization algorithm that obtains guarantees by only assuming a bound on the difference between the loss and the hint. A reader who is only interested in the online learning ideas may assume $D_t = D_{0}$. \cref{sec:acceleration} presents our accelerated radiant dissent optimization algorithm, making use of \cref{sec:our_optimistic_OL} in full generality.

\section{An unaccelerated method}\label{sec:unaccelerated}

Here, we present a simple technique that allows for the \emph{radiant dissent} phenomenon for the suboptimal but important algorithms of steepest descent. This technique is different from and complementary to the one in our main theorem in later sections. It serves as a warm-up with a simple idea: if we use backtracking line search for each geometry, and we take the iterate that promises greatest guaranteed descent, we converge at the fastest speed of several steepest descent methods, up to a small overhead.

Steepest descent is a method with $O(1 / T)$ convergence rate for a convex $L$-smooth objective $f:\R^d \to \R$ with respect to $\norm{\cdot}$, whose update is defined as 
\[
    x_{t+1} \gets \argmin_x \big\{f(x_t) + \innp{\nabla f(x_t)}{x-x_t} + \frac{L}{2}\norm{x-x_t}^2\big\}.
\] 
That is, the next iterate minimizes the upper bound given by the smoothness inequality \cref{eq:smoothness} at the previous iterate $x_t$. Note that $f(x_t)$ can be removed from the $\argmin$ since it is a constant. The analysis combines convexity and the fact that smoothness provides some guaranteed decrease in function value.

For functions satisfying \cref{ass:smoothness}, we can enable a radiant dissent phenomenon and obtain the best of the rates from several steepest descent algorithms with a simple procedure. Using the same gradient, we take the update of the geometry $\norm{\cdot}_i$ that provides the most guaranteed decrease at each update, cf. \cref{line:steepest_descent_step,line:select_maximal_decrease} in \cref{alg:steepest-backtracking}. Since we may not know the smoothness constants a priori, we select estimates $L_i^\ell$ for each $i\in[k]$, which should be thought of as very small quantities. Then, we test whether the decrease did happen. If not, we double the estimate for such geometry, roll back, and proceed again. The algorithm works regardless of the value of $L_i^\ell$. Note that if it is small, it will not affect the convergence except for a small additive $\log_2(L_i / L_i^\ell)$ in the number of function evaluations. We denote the number of rounds by $T$ in \cref{alg:steepest-backtracking} but we note that it does not need to be fixed in advance.

\begin{algorithm}[h]
\caption{Radiant Dissent of Gradient Descent}
\label{alg:steepest-backtracking}
\begin{algorithmic}[1]
\raggedright
\Require Horizon $T$ and smoothness estimates $\Llow{i} > 0$. Initial point $\xinit$, and set $\hatL{-1}{i}=\Llow{i}$.
\FOR{$t=0,\ldots,T-1$}
    \State $\widehat{L}_{t, i} \gets \widehat{L}_{t-1, i}$
    \WHILE{true}
        \STATE $Q_{t, i}(s) :=\innp{\nabla \Obj(x_t)}{s - x_t}+\frac{\hatL{t}{i}}2\norm{s - x_t}^2_{i}$
        \STATE $s_{t,i}\in\argmin_s \  Q_{t, i}(s)$, for all $i \in \Iset$\label{line:steepest_descent_step}
        \STATE $i_t\in\argmin_{i\in \Iset} \ Q_{t, i}(s_{t, i})$\label{line:select_maximal_decrease}
        \If{$f(s_{t,i_t}) \leq f(x_t)+Q_{t, i_t}(s_{t, i_t})$}\label{eq:accepting_gradient_descent}
        \State \textbf{break}
        \EndIf
        \STATE $\hatL{t}{i_t}\gets2\hatL{t}{i_t}$
    \ENDWHILE
    \STATE $x_{t+1}\gets s_{t,i_t}$\label{line:asdf}
\ENDFOR
    \STATE \textbf{return} $x_T$.
\end{algorithmic}
\end{algorithm}

We now present the guarantees of our algorithm. 

\begin{proposition}%
\linktoproof{prop:steepest-backtracking}
\label{prop:steepest-backtracking}
Under \cref{ass:smoothness}, let
\[
    D_i:=\diam_{\norm{\cdot}_i}\bigl(\{x:f(x)\le f(x_0)\}\bigr).
\]
Then, the iterates $x_t$ of \cref{alg:steepest-backtracking} satisfy
\[
    \Obj(x_T) -\Obj(\xast) \le \min_{i\in\Iset} \ \frac{4(\Lsmooth{i} \vee L_i^\ell)D_i^2}{T},
\]
while computing $T$ gradients and at most
\(
    T + 1 + \sum_i\left\lceil 0 \vee \log_2(\Lsmooth{i}/\Llow{i})\right\rceil
\) 
function evaluations.
\end{proposition}

The idea for \cref{prop:steepest-backtracking} does not work for accelerated algorithms, which are more complex and each has its own momentum and other variables. In order to achieve accelerated rates, in the next section we design a new optimistic online learning algorithm. 

\section{Optimistic online learning with bounded \residualword{\textbf{residuals}}}\label{sec:our_optimistic_OL} %

The strong connection between betting and online learning we mentioned in \cref{sec:related-work} has produced a number of comparator-adaptive results. That is, results that hold for every comparator, without needing to know its magnitude in advance. In this section, we expand the toolbox of comparator-adaptive algorithms by obtaining a new method for online linear optimization via betting. Our algorithm is optimistic, that is, the algorithm receives a hint $h_t \in \R^d$ and plays an action $x_t$ in some feasible set. Then, an adversary selects a linear loss $\innp{g_t}{\cdot}$. Unlike regular online learning regret bounds, which often depend on $\norm{g_t}$, optimistic algorithms use the hint to obtain low regret when the hint is close to $g_t$, often by obtaining regret bounds that depend on $\norm{g_t - h_t}$ instead. However, for comparator adaptive methods, prior optimistic algorithms required the losses $g_t$ and the hints $h_t$ to be bounded. In the sequel, we present an algorithm where we do not require $g_t$ nor $h_t$ to be bounded, but we only require it for $\norm{g_t - h_t}$. We first work in the one-dimensional case, with losses in $\R$, and then we apply known black-box reductions to the $d$-dimensional case~\citep{cutkosky2018blackbox}.

Moreover, comparator-adaptive online learning algorithms commonly assume a fixed bound for the magnitude of the losses. For our optimization application, we will further require a slight generalization, namely that the bound can change over time, as long as it is predictable, that is, it is obtained before observing the loss. Indeed, in our application, we do not know such a bound in advance. Hence, we will start with a guess, and we will increase it if it is not valid, pretending the step did not happen for the online learning algorithm, and continue. This guessing and rolling back is not valid in regular online learning since we always pay some regret for every round. But in offline optimization, we can select only the rounds we want to be valid, ignoring those where our bounds were not correct, and then perform an online-to-batch conversion using only the rounds where the bound was valid.

We now introduce our online learning \cref{alg:predictable-residual-bound-betting}. Starting with Wealth $\delta$, at round $t$, the learner chooses $z_t\in\R$ after having seen the hint $h_t \in \R$, and then observes the linear loss $z\mapsto g_tz$, using which the Wealth is updated, cf. \cref{line:wealth_update}.  Write
\[
\begin{aligned}
  Q_t&=\sum_{s=1}^t \paren{g_s-h_s}^2,
  &S_t&=-\sum_{s=1}^t g_s,\\
  D_t&\geq \abs{g_t-h_t}, \quad \text{ and }
  &\B_t&=\brac{-\frac1{2\bar D_t},\frac1{2\bar D_t}},
\end{aligned}
\]
where $D_t>0$ is the predictable \residualword{residual} bound known before $z_t$ is played,
$D_0>0$ is the initial \residualword{residual} scale, and $\B_t$ is the betting domain, where
\(
  \bar D_t=\max\set{D_0,D_1,\dots,D_t}.
\)
We use a nondecreasing function in the quantity $H_t$ for our betting algorithm, which acts as a variance prior. Let
\(
  \Gamma:[D_0,\infty)\to[1,\infty)
\)
and write
\[
  \Gamma_t=\Gamma(\bar D_t),
  \qquad
  H_t=4\Gamma_t\bar D_t^2 .
\]
Since $\bar D_t$ is predictable, so are $\Gamma_t$ and $H_t$.
Our results hold for any
$\Gamma$, and depend on it via $H_t$, but for our optimization algorithm we will have a loose upper bound $R^U>0$ on the initial distance to the minimizer, and will use\footnote{We did not attempt to optimize the constants.}
\begin{equation}\label{eq:choice_of_Gamma}
\begin{aligned}
  \Gamma_{R^U,\delta}(D){=}64\biggl(&1+\log\paren{1+\frac{2DR^U}{\delta}} +32\log\frac{eD}{D_0}\biggr).
\end{aligned}
\end{equation}

\begin{algorithm}[h]
    \caption{Optimistic betting with predictable \residualword{residual} bounds $D_t$}
\label{alg:predictable-residual-bound-betting}
\begin{algorithmic}[1]
\raggedright
\Require Origin budget $\delta>0$, initial scale $D_0>0$, nondecreasing prior schedule $\Gamma:[D_0,\infty)\to[1,\infty)$
\State $Q_0\gets0$, $G_0\gets0$, $\bar D_0\gets D_0$, $\Wealth_0\gets\delta$
\For{$t=1,2,\ldots$}
    \State Obtain hint $h_t$ and bound $D_t \geq \abs{g_t - h_t}$
    \Statex{\color{mygray}($g_t$ is to be observed yet)}
  \State $\bar D_t\gets\max\{\bar D_{t-1},D_t\}$ 
  \State  $\Gamma_t\gets\Gamma(\bar D_t)$
  \State $H_t\gets4\Gamma_t\bar D_t^2$, 
  \State $\B_t\gets[-1/(2\bar D_t),1/(2\bar D_t)]$
  \State $v_t{\gets}\argmin_{v\in\B_t}\set{(H_t{+}Q_{t-1})v^2{+}(G_{t-1}{+}h_t)v}$
  \State Play $z_t\gets\Wealth_{t-1}v_t\exp(-h_tv_t)$\label{line:exponential_correction}
  \State Observe loss $g_t$
    \State $\Wealth_t\gets\Wealth_{t-1}-g_tz_t$\label{line:wealth_update}
  \State $G_t\gets G_{t-1}+g_t$
  \State $Q_t\gets Q_{t-1}+\paren{g_t-h_t}^2$
\EndFor
\end{algorithmic}
\end{algorithm}

The most important part of \cref{alg:predictable-residual-bound-betting} is \cref{line:exponential_correction}, which presents an exponential correction to the betting based on the hint $h_t$. This is a key step that allows the algorithm to work with only a bound on the difference $\abs{g_t - h_t}$. We first analyze the resulting wealth.

\begin{proposition}%
\label{thm:predictable-wealth}
\linktoproof{thm:predictable-wealth}
    For \cref{alg:predictable-residual-bound-betting}, we have $\Wealth_t>0$ for all $t \geq 1$ and $\log(\Wealth_t / \delta)$ is lower bounded by%
\begin{equation*}
\begin{aligned}
  \max_{\abs{v}\le1/(2\bar D_t)}
  \set{vS_t-\paren{Q_t+H_t}v^2}-16\log\frac{Q_t+H_t}{H_0} .
\end{aligned}
\end{equation*}
\end{proposition}

Note that the logarithmic term in \cref{thm:predictable-wealth} is the cost of both the variance term $Q_t$ and the growth of the bound $D_t$ via $H_t$. When the bound is fixed, $D_t\equiv D_0$, it reduces to the term $\log(1+Q_T/H_0)$, which is common in other comparator adaptive algorithms. Further, the $\max$ from \cref{thm:predictable-wealth} can be computed in closed form: for $A>0$ and $D>0$, we have
\begin{equation}
  \max_{\abs{v}\le1/(2D)}\set{vs-Av^2}=
  \begin{cases}
    \frac{s^2}{4A}, & \abs{s}\le A/D,\\[1ex]
    \frac{\abs{s}}{2D}-\frac{A}{4D^2}, & \abs{s}> A/D.
  \end{cases}
\end{equation}
Now we are ready to present the regret guarantee of our algorithm.

\begin{theorem}%
\label{thm:predictable-regret}
\linktoproof{thm:predictable-regret}
Run \cref{alg:predictable-residual-bound-betting} for $T$ iterations and 
let \(
  b_T=\delta\paren{\frac{H_0}{Q_T+H_T}}^{16}.
\)
For every $u\in\R$, we upper bound $\Reg_T(u)$ by
\begin{align*}
  &\delta+\abs{u}\biggl[
    2\paren{Q_T+H_T}
    \log\paren{1+\dfrac{2\paren{Q_T+H_T}u^2}{b_T^2}}
    \biggr]^{1/2},\\[-0.5ex]
  &\qquad\text{if }\abs{u}
    \le \dfrac{b_T}{2\bar D_T}
    \exp\paren{\dfrac{Q_T+H_T}{4\bar D_T^2}}, \ and \\[1ex]
  &\delta+\abs{u}\biggl(
    2\bar D_T\log\dfrac{2\bar D_T\abs{u}}{b_T}
  +\dfrac{Q_T+H_T}{2\bar D_T}
    -2\bar D_T\biggr),\\[-0.5ex]
  &\qquad\text{otherwise}.
\end{align*}
Moreover, if $\Gamma_{R^U,\delta}$ is chosen as in
\cref{eq:choice_of_Gamma}, then the first case applies to every
$\abs{u}\le R^U$.
\end{theorem}

Our optimization algorithm will exclusively use the first bound. We will make use of a large but valid upper bound $R^U$ on the initial distance to the minimizer, and the rate will incur a logarithmic factor depending on the ratio of the bound and the true distance.

Now, we use the generic reduction from \citet{cutkosky2018blackbox} with our optimistic comparator-adaptive algorithm. The reduction consists of splitting the action into magnitude and direction, letting our algorithm provide the magnitude, while the direction is obtained from an optimistic FTRL method constrained to the unit ball of $\norm{\cdot}$, given a strongly convex regularizer over the ball~\citep{rakhlin2013optimization}.
For a norm $\norm{\cdot}$ with dual $\norm{\cdot}_\ast$, the direction learner uses a
continuous $1$-strongly convex regularizer $\psi$ on the unit ball
of $\norm{\cdot}$ and predicts
\begin{equation}\label{eq:normed-direction-update}
  w_t=\argmin_{\norm{w}\le1} \ 
    \left\{\eta_t\psi(w)+\langle \sum_{s=1}^{t-1} g_s+h_t,w\rangle\right\}.
\end{equation}
Here, $\eta_t=\sqrt{\sum_{s=1}^{t-1}\norm{g_s-h_s}_\ast^2 + \paren{\max_{0\le s\le t}D_s}^2}$. 
The scalar magnitude learner instead receives
\(
  \widehat h_t=\innp{h_t}{w_t},
  \widehat g_t=\innp{g_t}{w_t},
\)
and the final prediction is $x_t=z_tw_t \in \R^d$, where $z_t$ is the scalar prediction.
If
\(
  D_t\ge\norm{g_t-h_t}_\ast,
\)
then
\(
   D_t\ge
  \abs{\widehat g_t-\widehat h_t}.
\)
Thus, the scalar theorem applies with the same predictable \residualword{residual} bounds. We focus on the regret when using $\Gamma_{R^U,\delta}$ in \cref{eq:choice_of_Gamma} and $\norm{u} \leq R^U$ as it is what we require for the optimization result.

\begin{proposition}%
\label{thm:normed-predictable-regret}
\linktoproof{thm:normed-predictable-regret}
Run \cref{eq:normed-direction-update} with a $1$-strongly convex regularizer $\psi$ in a norm $\norm{\cdot}$ as a direction learner, and \cref{alg:predictable-residual-bound-betting} as a scalar learner with valid \residualword{residual} bounds $D_t$,
    budget $\delta$, and $\Gamma_{R^U,\delta}$ from \cref{eq:choice_of_Gamma}, for a radius level $R^U>0$. Then, for $C = 3 + \max_{\norm{w} \leq 1} \psi(w) - \min_{\norm{w} \leq 1} \psi(w)$ and every $\norm{u}\le R^U$, we have $\Reg_T(u)$ is upper bounded by
\begin{equation}\label{eq:regret_condition}
  \delta+ \widetilde O\!\left( C\norm{u}\sqrt{ \sum_{t=1}^T\norm{g_t-h_t}^2_\ast +\paren{\max_{0\le t\le T}D_t}^2} \right).
\end{equation}
\end{proposition}
Above $\bigotilde{\cdot}$ omits logarithmic factors with respect to $1 / \delta$ and other parameters.

Next, we introduce our accelerated radiant dissent algorithm, where we use one learner per geometry $i$.

\section{Acceleration}\label{sec:acceleration}

Let $f:\R^d \to \R$ satisfy \cref{ass:smoothness}. Our algorithm and its analysis are based on an accelerated scheme consisting of tackling the convex-concave Fenchel game for the functional
\begin{equation}\label{eq:fenchel_game}
  \Phi(x,y)=\innp{x}{y}-f^*(y)
\end{equation}
using online-learning algorithms, where recall, $f^\ast$ is the Fenchel conjugate of $f$ and is $(1/L_i)$-strongly convex in $\norm{\cdot}_{i, \ast}$ by duality. By the definition of the Fenchel dual and $f^{\ast\ast} = f$ for convex functions, we have that the value of the game equals the minimum of $f$. For more details about the Fenchel-game framework, see \citet{wang2021noregret}.

The key innovations in our analysis are the use of our new algorithm in \cref{sec:our_optimistic_OL}, an observation about the $y$-player automatically adapting to all geometries, and a mechanism that provides valid upper bounds on residual norms by playing, doubling, and rolling back the algorithms, while performing the online-to-batch conversion only on iterates with valid bounds, and showing that the number of such rollbacks is small.

In the aforementioned convex-concave game, we can have the $x$ and $y$ players play alternatively, with $x$ going first. Given any positive weights $a_t > 0$, we define the losses at the $t$-th turn for the online game of each player as the weighted functional at the action $(x_t, y_t)$ computed from the other player's actions up to time $t$ inclusive, with a change of sign for $y$ to keep the minimization convention: $x\mapsto a_t \Phi(x,y_{t})=a_t (\innp{x}{y_{t}} - f^\ast(y_{t}))$ for $x$, and $y\mapsto - a_t \Phi(x_t,y)= a_t (f^*(y)-\innp{x_t}{y})$ for $y$. The weights $a_t$ are selected online by the algorithm. We will choose $\bar{x}_T :=\frac{1}{A_T}\sum_{t=1}^T a_t x_t$, with $A_T := \sum_{t=1}^T a_t$ as the point to be returned after $T$ steps.

In the setting above, it is easy to show \citep{wang2021noregret} that we have
\begin{equation}\label{eq:fenchel-conversion}
  f(\barx_T)-f(x^\ast)
  \le
  \frac{\Reg_T^x(x^\ast)+\Reg_T^y}{A_T},
\end{equation}
where $\Reg_T^x(x^\ast)$ and $\Reg_T^y$ are the regrets for the $x$ and $y$ games for the losses above with respect to $x^\ast$ and the best fixed action, respectively. Thus, it is enough to provide online learning algorithms for the players and their regret bounds in order to obtain a convergence guarantee. Due to the alternation, the loss is known in advance for the $y$-game, and in that case we play the response to the $\bar{x}_t$ action, a strategy known as prescient follow-the-leader,
namely $y_t = \argmin_y \ \sum_{s=1}^t a_s (f^\ast(y) - \innp{x_s}{y}) = \nabla f(\bar{x}_t)$. Given that $f^\ast$ is strongly convex, the regret of this action is nonpositive. In fact, a simple but key observation is that under \cref{ass:smoothness}, the regret for $y$ after $T$ steps simultaneously satisfies
\[
 \Reg_T^y \leq -\frac1{2L_i} \sum_{t=2}^TA_{t-1}\norm{y_t-y_{t-1}}^2_{i,*}
\] 
for all $i \in [k]$ in spite of the algorithm not being tailored to the norms, cf. \cref{lem:ftl-plus}. This term will be key to cancel some terms depending on the $x$-player error.

For the regret minimization problem for the $x$-player, we pass linearized losses $a_t \innp{\nabla_x \Phi(x,y_{t})}{\cdot}=a_t \innp{y_{t}}{\cdot}= a_t \innp{\nabla f(\bar{x}_{t})}{\cdot}$ to the algorithm, which only upper bounds the regret with respect to the nonlinearized ones. 
We aggregate the predictions of the optimistic online learning algorithms in \cref{sec:our_optimistic_OL} for each geometry $i\in[k]$, with $a_t \nabla f(\bar{x}_{t-1})$ as a hint. This aggregation of the predictions is what causes the \emph{radiant dissent} phenomenon, as long as the algorithms satisfy the regret bound \cref{eq:regret_condition}, which requires the residual bounds $D_i$ to be valid in order to accept an iterate, that is, $D_i \geq \norm{g_t - h_t}_{i,\ast}$. Achieving the latter requires a careful treatment. If not all $D_i$ estimates are valid, we double the one that violates the inequality the most multiplicatively. We also grow $D_i$ before an iterate in order to ensure it is not small in comparison to the previous gradient. Note that the next iteration after doubling an estimate $D_i$ depends on its new value, and so it is not clear a priori that the process will not run forever. With our algorithm, we can show that indeed the number of times that we need to double the estimates is logarithmic in the problem's parameters.

Finally, we require an upper bound $R_i^U \geq \norm{x^\ast}_i$ on the initial distance to a minimizer in $\norm{\cdot}_i$. It is a mild requirement since often one has an estimate of the size of the problem. We can select a large upper estimate, and we only pay logarithmic factors in $R^U_i$ in the convergence rates. We note that it is common to require a loose bound on the initial distance to a minimizer in parameter-free optimization \citep{ivgi2023dog,kreisler2024accelerated} and in some cases it is even necessary \citep{carmon2026price}.

\begin{algorithm}[h]
\caption{Accelerated Radiant Dissent}
\label{alg:residual-acceptance}
\begin{algorithmic}[1]
\raggedright
\Require Budgets $\delta,D_0>0$, geometries $i\in\Iset$, and
    valid comparison radii $R_i^U \geq \norm{x^\ast}_i > 0$. Initial point $x_0 = 0$ wlog
    \State Initialize learners $\mathcal O_i$ from \cref{thm:normed-predictable-regret} in $\norm{\cdot}_i$
\State $D_i\gets D_0$ 
\State $V_{0,i}\gets0$ for every $i$
\State $A_0\gets1$ 
\State $\bar x_0\gets0, y_0\gets\nabla f(0)$
\For{$t=1,2,\ldots T$}
    \State Save states from $\mathcal{O}_i$, $\forall i$
  \While{true}
    \State Set $r_t$ by \cref{eq:residual-acceptance-stepsize}, $a_t \gets \sqrt{r_t A_{t-1}}$
    \State \textbf{if} $a_t\norm{y_{t-1}}_{i,*}>D_i/4$ for some $i$ \textbf{then }\label{line:if_for_gradient_too_large}
      \State \qquad $D_{i}\gets2D_{i}$; \textbf{continue; endif} \label{line:residual-acceptance-hint}
    \State $x_t \gets \sum_{i\in\Iset}\mathcal O_i(D_i,a_ty_{t-1})$
    \State $\bar x_t\gets\bigl(A_{t-1}\bar x_{t-1}+a_tx_t\bigr)/(A_{t-1}+a_t)$
    \State $y_t\gets\nabla f(\bar x_t)$
    \If{$a_t\norm{y_t-y_{t-1}}_{i,*} \leq D_i,$ $\forall i \in [k]$}\label{line:residual_test}
      \State \textbf{break}
    \Else
      \State $i_t\in\argmax_{j\in\Iset}a_t\norm{y_t-y_{t-1}}_{j,*}/D_j$\label{line:residual-acceptance-residual}
      \State Restore all $\mathcal{O}_i$ states, $D_{i_t}\gets2D_{i_t}$ \label{line:rollback}
    \EndIf
  \EndWhile
  \State Pass loss $a_ty_t$ to every $\mathcal O_i$
  \State $V_{t,i}\gets V_{t-1,i}+a_t^2\norm{y_t-y_{t-1}}_{i,*}^2$, $\forall i$
  \State $A_t\gets A_{t-1}+a_t$
\EndFor
    \State \textbf{return} $\bar x_T$
\end{algorithmic}
\end{algorithm}

Finally, we can present our accelerated guarantee.

\begin{restatable}[Accelerated Radiant Dissent]{theorem}{acceleratedradiantdissent}
\label{thm:residual-acceptance}\linktoproof{thm:residual-acceptance}
    Under \cref{ass:smoothness}, \cref{alg:residual-acceptance} outputs $\bar{x}_T$ after computing $\bigotilde{T+k}$ gradients, and satisfies
\begin{equation*}
  f(\bar x_T)-f(x^\ast)
  \le\bigotildel{\frac{C_{\max}^2}{T^2}
    \min_{i\in\Iset}\left\{
        L_i\norm{x^\ast}_i^2 + \widetilde{\delta}_i \right\}},
\end{equation*}
where $C_{\max}$ is the maximum of the norm-dependent constants $C_i$ in \cref{thm:normed-predictable-regret}, and $\widetilde{\delta}_i = k\delta + C_i^2D_0^2 / L_i$.
\end{restatable}

Note that $\tilde{\delta}_i$ is proportional to the small user-defined initial quantities $\delta$ and $D_{0}$ that can be made arbitrarily small at the expense of logarithmic factors depending on their inverses. For the $p$-norm case, where $p \in [1, 2]$, the maximum constant $C$ from \cref{thm:normed-predictable-regret} is $\bigo{\log(d)}$, see the regularizers in \cref{sec:setting}.

\cref{alg:residual-acceptance} and the convergence analysis in \cref{thm:residual-acceptance} are novel even when we only have one base algorithm, that is, for $k=1$. This provides a solution to the open question in \citet{orabona2023normalized}, of independent interest, about achieving accelerated optimization rates making use of comparator-adaptive algorithms.

\begingroup
\section{Experiments}\label{sec:experiments}

\begin{figure*}[t]
\centering
\includegraphics[width=0.49\textwidth]{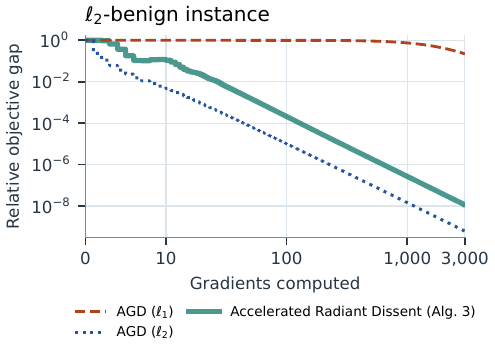}\hfill
\includegraphics[width=0.49\textwidth]{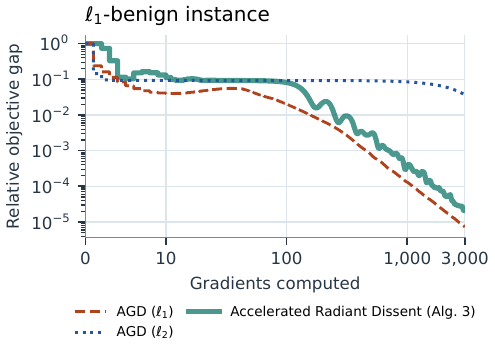}
\caption{Relative objective gap of the accelerated methods on the quadratic instances, as a function of the number of gradients computed. \cref{alg:residual-acceptance} adapts to the best geometry in each instance.}
\label{fig:experiments}
\end{figure*}

We test whether our algorithms adapt when the favorable geometry changes. We use the $\ell_1$ and $\ell_2$ norms, so $k=2$, in dimension $d=10^5$, and we compare \cref{alg:residual-acceptance} with the optimal accelerated gradient descent (AGD) algorithm in each of the two geometries, using regularizer $\norm{x}_2^2/2$ for $\ell_2$ and a scaled $\norm{x}_p^2$ with $p=1+1/\log d$ for $\ell_1$. Each AGD baseline needs to know in advance which geometry to use, while \cref{alg:residual-acceptance} does not. No method knows the smoothness constants, and the AGD baselines estimate them by backtracking.

We use the quadratic objective $f(x)=\frac12(x-x^\ast)^\top H(x-x^\ast)$ with $x_0=0$, for which $L_2=\lambda_{\max}(H)$ and $L_1=\max_j H_{jj}$, cf. \cref{ex:geometry-preferences}, and we design two instances. In the \emph{$\ell_2$-benign instance}, we set $H=\operatorname{diag}((j/d)^2)_{j=1}^d$ and the dense minimizer $x^\ast=\mathbf 1/\sqrt d$. Then $L_1=L_2=1$, but $\norm{x^\ast}_1^2=d$ and $\norm{x^\ast}_2^2=1$, so the $\ell_2$ geometry is favorable because of the initial distance. In the \emph{$\ell_1$-benign instance}, we set $H=\operatorname{diag}(b)+\mathbf 1\mathbf 1^\top$, with $b_j$ evenly spaced in $[1/20,1]$, and the compressible minimizer $x^\ast_j=(-1)^{j-1}j^{-3/2}$. The dense direction $\mathbf 1$ is stiff, so that $L_2\geq d$ while $L_1=2$, and we have $\norm{x^\ast}_1^2\leq 9$ and $\norm{x^\ast}_2^2\in[1,3/2]$. Thus, the $\ell_1$ geometry is favorable because of the smoothness constant. In both instances, the ratio between the larger and the smaller value of $L_i\norm{x^\ast}_i^2$ grows linearly with $d$, and it is several thousand or more in our experiments.

The computation of gradients is the bottleneck of first-order methods, and so we measure performance by the number of gradients computed. Each method computes $3{,}000$ gradients, where for \cref{alg:residual-acceptance} we also count the gradients discarded on a rollback. On top of each gradient computation, \cref{alg:residual-acceptance} only performs a few simple operations, such as adding vectors and computing norms, so its overhead with respect to AGD is negligible. For the implementation, we use constants that are less conservative than the ones in our proofs, see \cref{sec:experiments-details}.

\cref{fig:experiments} shows the relative objective gap $(f(x)-f(x^\ast))/(f(x_0)-f(x^\ast))$ of the output of each method. In each instance, AGD in the unfavorable geometry makes little progress and stalls far from the minimum. In contrast, \cref{alg:residual-acceptance} closely follows the convergence of AGD in the favorable geometry, with a small overhead, without knowing the favorable geometry in advance. In \cref{sec:experiments-details}, we give more details, we report the final relative gaps of all methods, and we show analogous results for the unaccelerated methods, including \cref{alg:steepest-backtracking}, and for logistic regression with natural instances that make the problem benign in each of these geometries.

\endgroup

\section{Conclusion}
In this work, we showed that acceleration and adaptation to several geometries can be
achieved simultaneously using a single gradient computation. The main ingredients are a comparator-adaptive optimistic online learner whose guarantee
requires a predictable bound only on the difference between the loss and the
hint, along with Fenchel game acceleration, the natural norm adaptivity of prescient follow-the-leader, and a rollback procedure to duplicate some estimates and perform online-to-batch only on valid iterates. This approach yielded the accelerated rate of the best eligible geometry, up to logarithmic and initialization terms, and resolves
the acceleration open question in \citet{orabona2023normalized} when specialized to a single geometry. We also
obtained best-of-$k$-geometries guarantees for unaccelerated steepest descent.

\clearpage

\FloatBarrier
\subsubsection*{Acknowledgements}
David Martínez-Rubio was partially funded by grant PID2024-160448NA-I00, a fellowship of the Bank Foundation ``la Caixa'' (ID 100010434) with code LCF/BQ/PI25/12100033, and a 2025 Leonardo Grant for Scientific Research and Cultural Creation from the BBVA Foundation. David Martínez-Rubio thanks OpenAI for free access to their models.

\subsection*{AI use statement}

This work was elaborated in combination with ChatGPT 5.5. The conceptual frameworks and main ideas in this work are from the authors, while AI was used to accelerate computations, refine hypotheses, check, elaborate some proofs, and writing. The authors take responsibility for the final content of this work.

\subsubsection*{References}
\printbibliography[heading=none]

\clearpage
\appendix
\onecolumn

\section{Proof of the Lipschitz result in preliminaries}

\begin{proof}[\linkofproof{prop:lipschitz-best-of-lp}]
If $G_2=0$, then $f$ is constant and the claim is immediate. Assume $G_2>0$.
Run the online linear optimization algorithm underlying
\citep[Theorem 2]{cutkosky2019combining}, initializing each of its base
learners with origin budget $\delta T/G_2$. At round $t$, let
$w_t\in\R^d$ be its prediction, query a subgradient
$s_t\in\partial f(z_t)$ at
\[
  z_t=x_0+w_t,
\]
and give the online algorithm the linear loss
\[
  \ell_t(w)=\innp{g_t}{w},
  \qquad
  g_t=\frac{s_t}{G_2}.
\]
    These losses satisfy the normalization required by the online guarantee in \citet{cutkosky2019combining}. To
see this, fix $p\in[1,2]$ and let $q\in[2,\infty]$ be its conjugate exponent so that $1 / p + 1/ q = 1$.
    If a $f:\R^d \to \R$ is $G_p$ Lipschitz in $\norm{\cdot}_p$, then all of its subgradients $s_t$ satisfy $\norm{s_t}_{q} \leq G_p$. In particular, $\norm{g_t}_2\le1$.

We next make explicit the logarithmic factors in the online guarantee. The proof in \citet[Theorem~2]{cutkosky2019combining} uses the exponents
\[
  q_0=2,
  \qquad
  \frac1{q_i}=\frac1{q_{i-1}}-\frac1{\log d},
  \qquad
  \frac1{p_i}+\frac1{q_i}=1,
\]
for $i=1,\ldots,\lfloor\log(d)/2\rfloor$. Thus, it combines
$m_d=1+\lfloor\log(d)/2\rfloor$ base learners. For one exponent $r$ in this
grid, let $s$ be its conjugate and set
$V_s=\sum_{t=1}^T\norm{g_t}_s^2$. Apply the one-dimensional case of
\citet[Theorem 8]{cutkosky2018blackbox} to the scalar learner, whose
projected losses have squared sum at most $V_s$. Its two logarithms
contain the factors $(1+4V_s)^{9/2}$ and $(8V_s+2)^{10}$, respectively.
The reduction in their Theorem~2 adds
$O(\norm{v}_r\sqrt{V_s/(r-1)})$ for the unit-ball direction learner.
Dropping the negative linear term in the scalar bound and upper bounding
its maximum by a sum of nonnegative terms therefore gives
\begin{equation}\label{eq:explicit-single-p-regret}
\begin{aligned}
  \Reg_T^{(r)}(v)
  \le C_0\biggl[&\frac{\delta T}{G_2}
  +\frac{\norm{v}_r}{\sqrt{r-1}}
  \biggl\{
    \log\paren{1+\frac{8G_2\norm{v}_r(1+4V_s)^{9/2}}{\delta T}}
  +\sqrt{V_s\left(
      1+\log\paren{
        1+\frac{5G_2^2\norm{v}_r^2(8V_s+2)^{10}}{\delta^2T^2}}
    \right)}
  \biggr\}\biggr],
\end{aligned}
\end{equation}
for every $v\in\R^d$, where $C_0$ is a universal constant. The inner $1$ makes each
logarithm nonnegative. The
outer $1$ under the square root absorbs the nonlogarithmic regret of the
unit-ball direction learner.

Set $u=x^\ast-x_0$ and, for conjugate exponents $p$ and $q$, write
$V_q=\sum_{t=1}^T\norm{g_t}_q^2$. The norm-grid lemma used in the proof of
Theorem~2 states that, for every $p\in[1,2]$, some grid point satisfies
\begin{equation}\label{eq:lp-grid-comparison}
  p_i\ge p,
  \qquad
  \norm{u}_{p_i}\le\norm{u}_p,
  \qquad
  \norm{g_t}_{q_i}\le e\norm{g_t}_q.
\end{equation}
Combining the $m_d$ base learners adds their origin guarantees. Applying
\cref{eq:explicit-single-p-regret} to the grid point in
\cref{eq:lp-grid-comparison}, and absorbing the numerical factors due to
$e$ into a universal constant $C$, gives
\begin{equation}\label{eq:explicit-best-p-regret}
\begin{aligned}
  \sum_{t=1}^T\innp{g_t}{w_t-u}
  \le C\biggl[&\frac{m_d\delta T}{G_2}
  +\inf_{p\in(1,2]}\frac{\norm{u}_p}{\sqrt{p-1}}
  \biggl\{
    \log\paren{1+\frac{8G_2\norm{u}_p(1+4V_q)^{9/2}}{\delta T}}\\
  &\qquad\qquad+\sqrt{V_q\left(
      1+\log\paren{
        1+\frac{5G_2^2\norm{u}_p^2(8V_q+2)^{10}}{\delta^2T^2}}
    \right)}
  \biggr\}\biggr].
\end{aligned}
\end{equation}

By Lipschitzness bounding the dual norm of the subgradient,
\[
  V_q
  =\frac1{G_2^2}\sum_{t=1}^T\norm{s_t}_q^2
  \le\frac{TG_p^2}{G_2^2}.
\]
For $p\in(1,2]$, set $R_p:=\norm{u}_p$ and define
\[
\begin{aligned}
  \mathcal E_{T,p}&:=
  \frac{G_p}{\sqrt T}
  \sqrt{1+\log\paren{1+\frac{5G_2^2R_p^2}{\delta^2T^2}
                    \paren{2+\frac{8TG_p^2}{G_2^2}}^{10}}}
  +\frac{G_2}{T}\log\paren{1+\frac{8G_2R_p}{\delta T}
                    \paren{1+\frac{4TG_p^2}{G_2^2}}^{9/2}}.
\end{aligned}
\]
Multiplying \cref{eq:explicit-best-p-regret} by $G_2/T$ and using the
preceding bound on $V_q$ therefore yields
\begin{equation}\label{eq:lipschitz-linear-regret-scaled}
  \frac1T\sum_{t=1}^T\innp{s_t}{w_t-u}
  \le C\left(
    m_d\delta
    +\inf_{p\in(1,2]}\frac{\mathcal E_{T,p}R_p}{\sqrt{p-1}}
    \right) \le \bigotildel{ \delta {+}\inf_{p\in(1,2]}\left(\frac{G_p}{\sqrt{T}}{+}\frac{G_2}{T}\right)\frac{\norm{x_0-x^\ast}_p}{\sqrt{p-1}}}.
\end{equation}

Return the average $\bar x_T=T^{-1}\sum_{t=1}^Tz_t$. Convexity of $f$ and
the subgradient inequality imply
\[
\begin{aligned}
  f(\bar x_T)-f(x^\ast)
  \le \frac1T\sum_{t=1}^T\paren{f(z_t)-f(x^\ast)}
  \le \frac1T\sum_{t=1}^T\innp{s_t}{z_t-x^\ast}
   = \frac1T\sum_{t=1}^T\innp{s_t}{w_t-u}.
\end{aligned}
\]
Substituting \cref{eq:lipschitz-linear-regret-scaled} proves the stated bound.
Indeed, $m_d=O(\log d)$ and
$\mathcal E_{T,p}=\widetilde O(G_p/\sqrt T+G_2/T)$, where the suppressed
factors are precisely the logarithms displayed in the definition of
$\mathcal E_{T,p}$. The construction makes one subgradient query per round
and runs $m_d$ base learners, each with an $O(d)$ update.
\end{proof}

\section{Proofs for the unaccelerated method}

\begin{proof}[\linkofproof{prop:steepest-backtracking}]
The descent certificate in \cref{eq:accepting_gradient_descent} of \cref{alg:steepest-backtracking} ensures that the method decreases the function value monotonically. Thus, $x_t$ and $\xast$ belong to
$\{x:f(x)\le f(x_0)\}$, and consequently $\widehat R_{T,i}:=\max_{0\le t\le T-1}\norm{x_t-\xast}_i \leq D_i$. We prove a more general statement where distances on the convergence bound depend on $\widehat R_{T,i}$ instead of $D_i$.

    Put $\bar L_i:=\max\{\Lsmooth{i},\Llow{i}\}$.  The smoothness inequality implies that the descent certificate $f(s_{t,i}) \leq f(x_t) + Q_{t,i}(s_{t,i})$ must hold whenever the algorithm's estimate $\hatL{t}{i}$ satisfies $\hatL{t}{i} \geq \Lsmooth{i}$.  Since estimates are doubled only after a failed certificate, throughout the run $\hatL{t}{i}\le2\bar L_i$: if $\Llow{i}\le \Lsmooth{i}$, the first estimate reaching or exceeding $\Lsmooth{i}$ is at most $2\Lsmooth{i}$, while if $\Llow{i}>\Lsmooth{i}$ the initial certificate already holds for geometry $i$ and no doubling of that geometry is needed.  Thus, geometry $i$ can be doubled at most $\lceil\log_2(\bar L_i/\Llow{i})\rceil$ times.  Moreover, Fenchel conjugacy of the squared norm gives
\[
 -\min_s Q_{t,i}(s)
 =-\min_s\left\{\innp{\nabla \Obj(x_t)}{s}+\frac{\hatL{t}{i}}2\norm{s}^2_i\right\}
 =\frac{\norm{\nabla \Obj(x_t)}^2_{i,*}}{2\hatL{t}{i}}.
\]

Let $\Delta_t=\Obj(x_t)-\Obj(\xast)$.  At round $t$, let
$i_t\in\argmin_{j\in[k]}\min_s Q_{t,j}(s)$ be the geometry selected by the
algorithm, and let $s_{t,i_t}\in\argmin_s Q_{t,i_t}(s)$ be the accepted
point.  At an accepted trial, simultaneously for every $i$,
\begin{align}
 \Delta_t-\Delta_{t+1}
 &\circled{1}[\geq]-Q_{t,i_t}(s_{t,i_t})
 =-\min_s Q_{t,i_t}(s)
 \circled{2}[\geq]-\min_s Q_{t,i}(s)
 =\frac{\norm{\nabla \Obj(x_t)}^2_{i,*}}{2\hatL{t}{i}}
 \circled{3}[\geq]\frac{\norm{\nabla \Obj(x_t)}^2_{i,*}}{4\bar L_i},\label{eq:steepest-accepted-descent}\\
 \Delta_t^2
 &\circled{4}[\leq]\innp[2]{\nabla \Obj(x_t)}{x_t-\xast}
 \circled{5}[\leq]\norm{\nabla \Obj(x_t)}^2_{i,*}\widehat R_{T,i}^2
 \circled{6}[\leq]4\bar L_i\widehat R_{T,i}^2(\Delta_t-\Delta_{t+1}).\label{eq:aux-steepest-accepted-descent}
\end{align}
Here $\circled{1}$ uses the accepted descent certificate
    $f(x_{t+1}) = f(s_{t,i_t})\le f(x_t)+Q_{t,i_t}(s_{t,i_t})$ from \cref{eq:accepting_gradient_descent} when successful, $\circled{2}$ uses the choice of $i_t$ as a minimizer of $\min_sQ_{t,j}(s)$ over $j \in [k]$,
$\circled{3}$ uses $\hatL{t}{i}\le2\bar L_i$, $\circled{4}$ is convexity of $f$, $\circled{5}$ uses Hölder's inequality and the definition of $\widehat{R}_{T,i}$, and finally $\circled{6}$ substitutes \cref{eq:steepest-accepted-descent} into the dual-norm bound.
    If $\Delta_{t+1}=0$, the claim is immediate.  Otherwise, monotonic decrease gives $\Delta_t > 0$ and, along with \cref{eq:aux-steepest-accepted-descent}, we have
\[
 \frac1{4\bar L_i\widehat R_{T,i}^2}
 \le\frac{\Delta_t}{4\bar L_i\widehat R_{T,i}^2\Delta_{t+1}}
 \le\frac1{\Delta_{t+1}}-\frac1{\Delta_t}.
\]
Summing from $t=0$ to $T-1$ and dropping $-1/\Delta_0$ gives $\Delta_T\le4\bar L_i\widehat R_{T,i}^2/T$.  Recall that $i$ was arbitrary so the inequality holds for all $i$, and also when applying $\widehat R_{T,i}\le D_i$, that yields the proposition statement.
\end{proof}

\section{Proofs for betting with predictable \residualword{\textbf{residual}} bounds}

In this section, we prove the regret bounds of our optimistic betting \cref{alg:predictable-residual-bound-betting} in \cref{thm:predictable-regret}. We start with some preliminary results. The following bound is immediate from \citet[Theorem 7.47]{orabona2019modern}, but for completeness we report here a proof from first principles.

\begin{lemma}[Optimistic FTRL decomposition]
\label{lem:oftrl-decomposition}
Let $\B_t=[-1/(2\bar D_t),1/(2\bar D_t)]$ be nested shrinking intervals and
let $H_t>0$ be nondecreasing. For losses and hints $g_t, h_t \in \R$, respectively, set
\[
  Q_t=\sum_{s=1}^t\paren{g_s-h_s}^2,
  \qquad
  \varphi_t(v)=g_tv+\paren{g_t-h_t}^2v^2,
  \qquad
  \widetilde\varphi_t(v)=h_tv .
\]
If
\[
  v_t\in\argmin_{v\in\B_t}
  \set{H_tv^2+\sum_{s=1}^{t-1}\varphi_s(v)+\widetilde\varphi_t(v)},
\]
then, for every $v\in\B_T$,
\[
  \sum_{t=1}^T\varphi_t(v_t)-\sum_{t=1}^T\varphi_t(v)
  \le
  H_Tv^2+
  \sum_{t=1}^T
  \frac{4\abs{\varphi_t'(v_t)-\widetilde\varphi_t'(v_t)}^2}{H_t+Q_t}.
\]
\end{lemma}

\begin{proof}
Set $\delta_t=\varphi_t-\widetilde\varphi_t$ and define the minimizer after
observing $g_t$ by
\[
  u_{t+1}\in\argmin_{w\in\B_t}
  \set{H_tw^2+\sum_{s=1}^t\varphi_s(w)}.
\]
We first compare the values at $v_t$ and $u_{t+1}$. Interleave the hint and
\residualword{residual} parts of each loss by defining, for $t=1,\ldots,T$,
\[
\begin{aligned}
  \psi_{2t-1}&=\widetilde\varphi_t,
  &\psi_{2t}&=\delta_t,\\
  \mathcal K_{2t-1}&=\mathcal K_{2t}=\B_t,
  &R_{2t-1}(w)&=R_{2t}(w)=H_tw^2.
\end{aligned}
\]
For each $j=1,\ldots,2T$, let
\[
  w_j\in\argmin_{w\in\mathcal K_j}
  \set{R_j(w)+\sum_{i=1}^j\psi_i(w)}.
\]
Then $w_{2t-1}=v_t$ and $w_{2t}=u_{t+1}$. We next show that, for every
$j=1,\ldots,2T$,
\begin{equation}\label{eq:explicit-minimizer-induction}
  \sum_{i=1}^j\psi_i(w_i)
  \le
  R_j(w_j)+\sum_{i=1}^j\psi_i(w_j).
\end{equation}
The case $j=1$ follows from $R_1(w_1)\ge0$. For $j\ge2$, suppose that the
inequality holds at $j-1$. Nestedness gives
$w_j\in\mathcal K_j\subseteq\mathcal K_{j-1}$, while monotonicity of $H_t$
gives $R_{j-1}\le R_j$. Therefore
\[
  \sum_{i=1}^j\psi_i(w_i)
  \le
  R_{j-1}(w_{j-1})+
  \sum_{i=1}^{j-1}\psi_i(w_{j-1})+\psi_j(w_j) \le
  R_{j-1}(w_j)+\sum_{i=1}^j\psi_i(w_j) \le
  R_j(w_j)+\sum_{i=1}^j\psi_i(w_j).
\]
The first inequality uses the induction hypothesis, the second uses the
definition of $w_{j-1}$, and the last uses $R_{j-1}\le R_j$. This proves
\cref{eq:explicit-minimizer-induction}. For $v\in\B_T=\mathcal K_{2T}$,
this inequality and the definition of $w_{2T}$ yield
\[
\begin{aligned}
  \sum_{t=1}^T\widetilde\varphi_t(v_t)
  +\sum_{t=1}^T\delta_t(u_{t+1})
  =\sum_{j=1}^{2T}\psi_j(w_j)
  \le R_{2T}(w_{2T})+\sum_{j=1}^{2T}\psi_j(w_{2T})
  \le R_{2T}(v)+\sum_{j=1}^{2T}\psi_j(v)
   =H_Tv^2+\sum_{t=1}^T\varphi_t(v).
\end{aligned}
\]
Since $\varphi_t=\widetilde\varphi_t+\delta_t$, rearranging gives
\begin{equation}\label{eq:oftrl-explicit-decomposition}
  \sum_{t=1}^T\varphi_t(v_t)-\sum_{t=1}^T\varphi_t(v)
  \le
  H_Tv^2+
  \sum_{t=1}^T\paren{\delta_t(v_t)-\delta_t(u_{t+1})}.
\end{equation}

Fix $t$ and define
\[
  M_t(w)=H_tw^2+\sum_{s=1}^{t-1}\varphi_s(w)
  +\widetilde\varphi_t(w),
  \qquad
  F_t(w)=M_t(w)+\delta_t(w).
\]
The points $v_t$ and $u_{t+1}$ minimize $M_t$ and $F_t$, respectively, over
$\B_t$. Moreover,
\[
  F_t(w)
  =(H_t+Q_t)w^2+\paren{\sum_{s=1}^t g_s}w.
\]
With $\Delta_t=v_t-u_{t+1}$, their first-order optimality conditions give
\[
  M_t'(v_t)\Delta_t\le0,
  \qquad
  F_t'(u_{t+1})\Delta_t\ge0.
\]
Since $F_t$ has second derivative $2(H_t+Q_t)$, these inequalities imply
\[
  \delta_t'(v_t)\Delta_t
  =\paren{F_t'(v_t)-M_t'(v_t)}\Delta_t
  \ge \paren{F_t'(v_t)-F_t'(u_{t+1})}\Delta_t
  =2(H_t+Q_t)\Delta_t^2.
\]
If $\Delta_t\ne0$, dividing by $\abs{\Delta_t}$ gives
\[
  \abs{\Delta_t}
  \le
  \frac{\abs{\delta_t'(v_t)}}{2(H_t+Q_t)}.
\]
Since $\delta_t(w)=(g_t-h_t)w+(g_t-h_t)^2w^2$ is convex,
\[
  \delta_t(v_t)-\delta_t(u_{t+1})
  \le \delta_t'(v_t)\Delta_t
  \le \abs{\delta_t'(v_t)}\abs{\Delta_t}
  \le \frac{\abs{\delta_t'(v_t)}^2}{2(H_t+Q_t)}
  \le \frac{4\abs{\delta_t'(v_t)}^2}{H_t+Q_t}.
\]
The inequality also holds when $\Delta_t=0$. Substitute it into
\cref{eq:oftrl-explicit-decomposition} and use
$\delta_t'=\varphi_t'-\widetilde\varphi_t'$.
\end{proof}

We now instantiate the above lemma to our specific losses and regularizers.

\begin{lemma}[Optimistic FTRL with shrinking betting domains]
\label{lem:adaptive-oftrl}
Let $g_1,\ldots,g_T$ be losses and $h_1,\ldots,h_T$ be hints in $\R$, and
set
\[
  r_t=g_t-h_t,
  \qquad
  G_t=\sum_{s=1}^t g_s,
  \quad \text{and} \quad
  Q_t=\sum_{s=1}^t r_s^2,
\]
with $G_0=Q_0=0$. Let $\bar D_t>0$ be nondecreasing and satisfy
$\abs{r_t}\le\bar D_t$, set
$\B_t=[-1/(2\bar D_t),1/(2\bar D_t)]$, and let
$0<H_0\le H_1\le\cdots\le H_T$.
If
\[
  v_t\in\argmin_{v\in\B_t}
  \set{(H_t+Q_{t-1})v^2+(G_{t-1}+h_t)v},
\]
then for every $v\in\B_T$, with
$\varphi_t(w)=g_tw+\paren{g_t-h_t}^2w^2$,
\[
  \sum_{t=1}^T\varphi_t(v_t)-\sum_{t=1}^T\varphi_t(v)
  \le
  H_Tv^2+16\log\frac{H_T+Q_T}{H_0}.
\]
\end{lemma}

\begin{proof}
Set $\widetilde\varphi_t(w)=h_tw$. The objective defining $v_t$ can be
written as
\[
\begin{aligned}
  (H_t+Q_{t-1})w^2+(G_{t-1}+h_t)w
  =
  H_tw^2+
  \sum_{s=1}^{t-1}\paren{g_sw+(g_s-h_s)^2w^2}+h_tw
  =
  H_tw^2+\sum_{s=1}^{t-1}\varphi_s(w)+\widetilde\varphi_t(w).
\end{aligned}
\]
Thus, \cref{lem:oftrl-decomposition} gives, for every $v\in\B_T$,
\begin{equation}\label{eq:adaptive-oftrl-from-decomposition}
  \sum_{t=1}^T\varphi_t(v_t)-\sum_{t=1}^T\varphi_t(v)
  \le
  H_Tv^2+
  \sum_{t=1}^T
  \frac{4\abs{\varphi_t'(v_t)-\widetilde\varphi_t'(v_t)}^2}
  {H_t+Q_t}.
\end{equation}
The derivative difference in the last sum is
\[
  \varphi_t'(v_t)-\widetilde\varphi_t'(v_t)
  =r_t+2r_t^2v_t.
\]
Since $\abs{r_t}\le\bar D_t$ and
$\abs{v_t}\le1/(2\bar D_t)$,
\[
  2\abs{r_t}^2\abs{v_t}
  \le
  \frac{\abs{r_t}^2}{\bar D_t}
  \le \abs{r_t}.
\]
Therefore,
\[
  \abs{\varphi_t'(v_t)-\widetilde\varphi_t'(v_t)}
  \le2\abs{r_t},
\]
so the last sum in \cref{eq:adaptive-oftrl-from-decomposition} is at most
\[
  16\sum_{t=1}^T\frac{r_t^2}{H_t+Q_t}.
\]
Define $U_t=H_t+Q_t$ for $t=0,\ldots,T$. Then $U_0=H_0$ and
\[
  U_t-U_{t-1}\ge r_t^2.
\]
The inequality follows from the monotonicity of $H_t$ and
$Q_t-Q_{t-1}=r_t^2$. Since $(x-y)/x\le\log(x/y)$ for $x\ge y>0$,
\[
\begin{aligned}
  \sum_{t=1}^T\frac{r_t^2}{H_t+Q_t} \le \sum_{t=1}^T\frac{U_t-U_{t-1}}{U_t} \le \sum_{t=1}^T\log\frac{U_t}{U_{t-1}} =\log\frac{H_T+Q_T}{H_0}.
\end{aligned}
\]
Substitute this bound into \cref{eq:adaptive-oftrl-from-decomposition}.
\end{proof}

\begin{lemma}[One-step \residualword{residual} correction]
\label{lem:one-step-residual}
Let $g=h+r$.  If $\abs{rv}\le1/2$, then
\[
    1-gv\exp(-hv)>0 \qquad\text{ and }\qquad \log\paren{1-gv\exp(-hv)}\ge -gv-r^2v^2 .
\]
\end{lemma}

\begin{proof}
Write $z=hv$ and $s=rv$.  Then
\begin{equation}\label{eq:first_ineq_residual_correction}
  1-gv\exp(-hv)
    =\exp(-z)\paren{\exp(z)-z-s} \geq \exp(-z)(1-s) > 0.
\end{equation}
where the inequality uses $\exp(z)-z\ge1$ for every $z\in\R$. Then, finally
\[
  \log\paren{1-gv\exp(-hv)}
    \circled{1}[\ge] -z+\log(1-s)
  \circled{2}[\ge] -z-s-s^2
  =-gv-r^2v^2,
\]
where $\circled{1}$ is \cref{eq:first_ineq_residual_correction}, and $\circled{2}$ is the elementary inequality $\log(1-s)\ge-s-s^2$ on
$[-1/2,1/2]$.
\end{proof}

\begin{proof}[\linkofproof{thm:predictable-wealth}]
The \residualword{residual}-bound validity condition and the choice $v_t\in\B_t$ give
$\abs{\paren{g_t-h_t}v_t}\le1/2$, so \cref{lem:one-step-residual} also gives
positivity of every wealth factor.  For any fixed
$v\in\B_T=[-1/(2\bar D_T),1/(2\bar D_T)]$,
\[
\begin{aligned}
  \log\frac{\Wealth_T}{\delta}
  &=
  \sum_{t=1}^T\log\paren{1-g_tv_t\exp(-h_tv_t)} \\
  &\circled{1}[\ge]
  -\sum_{t=1}^T\paren{g_tv_t+\paren{g_t-h_t}^2v_t^2} \\
  &\circled{2}[\ge]
  -\sum_{t=1}^T\paren{g_tv+\paren{g_t-h_t}^2v^2}
  -H_Tv^2
  -16\log\frac{Q_T+H_T}{H_0} \\
  &=
  vS_T-\paren{Q_T+H_T}v^2
  -16\log\frac{Q_T+H_T}{H_0}.
\end{aligned}
\]
Here, $\circled{1}$ applies \cref{lem:one-step-residual}, and $\circled{2}$
applies \cref{lem:adaptive-oftrl} with
$\varphi_t(v)=g_tv+\paren{g_t-h_t}^2v^2$.  Taking the supremum over
$v\in\B_T$ proves \cref{thm:predictable-wealth}.
\end{proof}

\begin{proof}[\linkofproof{thm:predictable-regret}]
Set $A=Q_T+H_T$, $D=\bar D_T$, and $b=b_T$.
For $s\in\R$, define
\[
  \Phi_{A,D}(s)\defi\sup_{\abs{v}\le1/(2D)}\set{vs-Av^2}.
\]
By \cref{thm:predictable-wealth} and the definition
of $\Phi_{A,D}$, the supremum in \cref{thm:predictable-wealth} equals
$\Phi_{A,D}(S_T)$.  Exponentiating and using $b_T=\delta(H_0/A)^{16}$ gives
\begin{equation}\label{eq:wealth_lb}
  \Wealth_T
  \ge
  b\exp(\Phi_{A,D}(S_T)).
\end{equation}
If
$\abs{u}\le \frac{b}{2D}\exp\paren{\frac{A}{4D^2}}$, then
\[
\begin{aligned}
	  \Reg_T(u)
	  &=
	  \sum_{t=1}^Tg_tz_t+uS_T
  \circled{1}[\le]
  \delta-b\exp(\Phi_{A,D}(S_T))+uS_T \\
  &\circled{2}[\le]
  \delta+\sup_{s\in\R}\set{us-b\exp(\Phi_{A,D}(s))} 
  \circled{3}[=]
  \delta+\sup_{r\ge0}\set{\abs{u}r-b\exp(\Phi_{A,D}(r))} \\
  &\circled{4}[\le]
  \delta+\abs{u}\sqrt{2A\log\paren{1+\frac{2A\abs{u}^2}{b^2}}}.
\end{aligned}
\]
Here $\circled{1}$ uses $\Wealth_T=\delta-\sum_tg_tz_t$,
    $S_T=-\sum_tg_t$, and the wealth lower bound \cref{eq:wealth_lb}.  In $\circled{2}$ we take the
supremum over $S_T\in\R$.  In $\circled{3}$ we use that $\Phi_{A,D}$ is even.
For $\circled{4}$, the derivative of the penalty
$b\exp(\Phi_{A,D}(r))$ at the branch point $r=A/D$ is
$\frac{b}{2D}\exp\paren{\frac{A}{4D^2}}$, so the assumed bound on $\abs{u}$
places the optimizer in the quadratic branch $\Phi_{A,D}(r)=r^2/(4A)$. Its
stationary point satisfies $r^2/(2A)=W(2A\abs{u}^2/b^2)$, where $W$ is the
Lambert-$W$ function, and we bound $W(x)\le\log(1+x)$.

If $\abs{u}>\frac{b}{2D}\exp\paren{\frac{A}{4D^2}}$, the optimizer is in the
linear branch
\[
  \Phi_{A,D}(r)=\frac{r}{2D}-\frac{A}{4D^2}.
\]
The first-order condition gives
\[
  r^\ast
  =
  2D\log\frac{2D\abs{u}}{b}+\frac{A}{2D},
\]
and substituting $r^\ast$ after $\circled{3}$ yields
\[
  \sup_{r\ge0}\set{\abs{u}r-b\exp(\Phi_{A,D}(r))}
  =
  \abs{u}\paren{
  2D\log\frac{2D\abs{u}}{b}
  +\frac{A}{2D}
  -2D
  }.
\]
Substituting the definitions of $A$, $D$, and $b$ gives the displayed regret
bound in \cref{thm:predictable-regret}.

It remains to justify the final assertion for the schedule in
\cref{eq:choice_of_Gamma}.  Let $D=\bar D_T$,
$\Gamma_T=\Gamma_{R^U,\delta}(D)$, $\Gamma_0=\Gamma_{R^U,\delta}(D_0)$,
and $A=Q_T+H_T$.  The first-case threshold is
\[
  \frac{\delta}{2D}\paren{\frac{H_0}{A}}^{16}
  \exp\paren{\frac{A}{4D^2}}.
\]
For fixed $D$, its logarithmic derivative in $A$ is
$-16/A+1/(4D^2)$, which is nonnegative for $A\ge64D^2$.  Since
$H_T=4\Gamma_TD^2$ and $\Gamma_T\ge16$, the threshold is minimized at
$A=H_T$.  At that value it is
\[
  \frac{\delta}{2D}
  \paren{\frac{\Gamma_0}{\Gamma_T}}^{16}
  \paren{\frac{D_0}{D}}^{32}
  \exp(\Gamma_T).
\]
Writing
\[
  \ell_T=
  1+\log\paren{1+\frac{2DR^U}{\delta}}
  +32\log\paren{\frac{eD}{D_0}}
\]
and $B(D)=\log(2DR^U/\delta)+32\log(D/D_0)$, the definition
\cref{eq:choice_of_Gamma} gives $B(D)\le\ell_T$ and $\ell_T\ge33$.
Moreover, since $\Gamma_T=64\ell_T$ and $\Gamma_0\ge1$,
\[
  16\log\frac{\Gamma_T}{\Gamma_0}
  \le
  16\log(64\ell_T)
  \le
  32\ell_T .
\]
Therefore,
\[
  \Gamma_T=64\ell_T
  \ge
  B(D)+16\log\frac{\Gamma_T}{\Gamma_0}.
\]
This is exactly the logarithmic condition that makes the displayed branch
threshold at least $R^U$.  Hence, the first case of
\cref{thm:predictable-regret} applies to every $\abs{u}\le R^U$.
\end{proof}

\section{Online learning algorithms for generic norms with strongly convex regularizers}

\label{sec:normed-learners}

In this proof, we provide the details for the standard analysis of the optimistic FTRL and the combination of magnitude and direction learning, along with a quantification of constants and log factors when using \cref{alg:predictable-residual-bound-betting}.

\begin{proof}[\linkofproof{thm:normed-predictable-regret}]
Fix a norm $\norm{\cdot}$ with dual $\norm{\cdot}_\ast$,
budgets $\delta,D_0>0$, and a radius $R^U>0$.
{Fix $u$ with $\norm{u}\le R^U$ and set
$\bar D:=\max\{D_0,D_1,\ldots,D_T\}$.
Subtracting the minimum of $\psi$ on the unit ball does not change
\cref{eq:normed-direction-update}, so we can safely assume that this minimum is zero.}
{Then $C=3+\max_{\norm{w}\le1}\psi(w)$.}
For $D\ge D_0$ and $s\ge0$, define
\[
\begin{aligned}
  \Gamma(D)&:=\Gamma_{R^U,\delta}(D),
  &H(D)&:=4\Gamma(D)D^2,\qquad H_0:=H(D_0),\\
  \lambda(s)&:=1+\log\left(1+\frac{2(R^U)^2s}{\delta^2}
                                  \left(\frac{s}{H_0}\right)^{32}\right),
  &\beta(D)&:=4\Gamma(D)\lambda(H(D)).
\end{aligned}
\]
The schedule $\Gamma_{R^U,\delta}$ is defined in
\cref{eq:choice_of_Gamma}. In particular,
$H(D)\lambda(H(D))=D^2\beta(D)$.

For arbitrary valid supplied \residualword{residual} bounds, use their running
maxima as in \cref{eq:normed-direction-update}. Thus, we may assume
$D_t\ge D_0$ is nondecreasing without changing the final maximum.
{Let $\mathcal O$ denote the direction and magnitude learner
described before \cref{thm:normed-predictable-regret}, with direction
update \cref{eq:normed-direction-update} and scalar update
\cref{alg:predictable-residual-bound-betting}. Write $W_t$ for its scalar
wealth.} Set {$G_t:=\sum_{s=1}^t g_s$ and
$V_t:=\sum_{s=1}^t\norm{g_s-h_s}_\ast^2$, initially zero, and}
\[
  \widetilde V_T:=\sum_{t=1}^T
              \norm{g_t-h_t}_\ast^2\lambda(V_t).
\]
We bound the direction regret first.
Let $w_t^+$ minimize $\eta_t\psi(w)+\innp{G_t}{w}$ on the unit
ball, and set $P_t:=\eta_t\psi(w_t^+)+\innp{G_t}{w_t^+}$,
with $P_0:=0$. Optimality of $w_t$, followed by
$\eta_t\ge\eta_{t-1}$ and $\psi\ge0$, gives
\[
  P_t\ge\eta_t\psi(w_t)+\innp{G_{t-1}+h_t}{w_t}
                   +\innp{g_t-h_t}{w_t^+}
      \ge P_{t-1}+\innp{g_t}{w_t}
                   -\innp{g_t-h_t}{w_t-w_t^+}.
\]
For $t=1$ the second inequality uses $G_0=0$ and $\psi\ge0$.
Strong convexity and optimality at $w_t$ and $w_t^+$, respectively, give
\[
\begin{aligned}
  \frac{\eta_t}{2}\norm{w_t-w_t^+}^2
    &\le\bigl(\eta_t\psi(w_t^+) + \innp{G_{t-1}+h_t}{w_t^+} \bigr) -  \bigl(\eta_t\psi(w_t) + \innp{G_{t-1}+h_t}{w_t} \bigr)
       \\
  \frac{\eta_t}{2}\norm{w_t-w_t^+}^2
    &\le \bigl(\eta_t\psi(w_t) +\innp{G_t}{w_t}\bigr)-\bigl(\eta_t\psi(w_t^+) +\innp{G_t}{w_t^+} \bigr)
\end{aligned}
\]
Adding these inequalities cancels the regularizer terms and gives
$\eta_t\norm{w_t-w_t^+}^2
\le\innp{g_t-h_t}{w_t-w_t^+}$, hence
    $\norm{w_t-w_t^+}\le\norm{g_t-h_t}_\ast/\eta_t$, which gives $\circled{1}$ below after Hölder's inequality.
Telescoping $P_t$ and using
$P_T\le\eta_T\psi(v)+\innp{G_T}{v}$ and reorganizing gives, for $\norm{v}\le1$,
\begin{align}\label{eq:reg_for_unit_magnitude}
\begin{aligned}
  \sum_{t=1}^T\innp{g_t}{w_t-v}
    &\le\eta_T\psi(v)+\sum_{t=1}^T \innp{g_t - h_t}{ w_t - w_t^+}\\
  &\circled{1}[\le]\eta_T\psi(v)+\sum_{t=1}^T\frac{\norm{g_t-h_t}_\ast^2}{\eta_t}\\
  &\circled{2}[\le]\eta_T\psi(v)+\sqrt2\sum_{t=1}^T
            \frac{V_t-V_{t-1}}{\sqrt{D_0^2+V_t}}\\
  &\circled{3}[\le]\eta_T\psi(v)+2\sqrt2\left(\sqrt{D_0^2+V_T}-D_0\right)
   \circled{4}[\le] C\sqrt{V_T+\bar D^2}.
\end{aligned}
\end{align}
Step \circled{2} bounds the denominator using $\norm{g_t-h_t}_\ast^2\le D_t^2$
{and $D_0^2+V_t\le2(D_t^2+V_{t-1})=2\eta_t^2$}.
Step \circled{3} uses $(V_t-V_{t-1})/\sqrt{D_0^2+V_t}\le2(\sqrt{D_0^2+V_t}-\sqrt{D_0^2+V_{t-1}})$ and telescopes. Step \circled{4} uses
$\eta_T\le\sqrt{V_T+\bar D^2}$ and $C=3+\max\psi$ since $2\sqrt{2} \leq 3$.

Recall the notation $\widehat g_t = \innp{g_t}{w_t}$ and $\widehat h_t = \innp{h_t}{w_t}$. For $\norm{u}>0$, decompose
$\innp{g_t}{z_tw_t-u}
=\widehat g_t(z_t-\norm{u})+\norm{u}\innp{g_t}{w_t-u/\norm{u}}$.
Since $|\widehat g_t-\widehat h_t|\le\norm{g_t-h_t}_\ast$,
the first branch of \cref{thm:predictable-regret} is valid since we assumed $\norm{u}\le R^U$. An upper bound on the logarithm for the projected quantities $\widehat{g}_t$ and $\widehat{h}_t$ in the first branch of \cref{thm:predictable-regret} is 
\begin{equation}\label{eq:true_log_factor}
  \lambda_T(u):=\log\left(1+
    \frac{2(V_T+H)\norm{u}^2}{\delta^2}
    \left(\frac{V_T+H}{H_0}\right)^{32}\right),
  \qquad H:=H(\bar D).
\end{equation}
Indeed, the projected scalar variance $\sum_{t=1}^T(\widehat g_t-\widehat h_t)^2=\sum_{t=1}^T\innp{g_t-h_t}{w_t}^2$ is at most $V_T$.
Moreover, $\lambda_T(u)\le\lambda(V_T+H)$ since
$\norm{u}\le R^U$. Put $F(s):=s\lambda(s)$. Then, using the first branch of \cref{thm:predictable-regret} and \cref{eq:reg_for_unit_magnitude}:
\[
\begin{aligned}
  \Reg_T(u)
  = \sum_{t=1}^T[\widehat g_t(z_t-\norm{u})+\norm{u}\innp{g_t}{w_t-u/\norm{u}}]
  \le\delta+\norm{u}\sqrt{2F(V_T+H)} +C\norm{u}\sqrt{V_T+\bar D^2}.
\end{aligned}
\]
To express this bound through $\widetilde V_T$, note that
$0\le s\lambda'(s)\le33$, $F'(s)\le34\lambda(s)$, and
$\lambda(2s)\le\lambda(s)+33\log2\le24\lambda(s)$. Thus
\[
\begin{aligned}
  F(V_T+H)
  &\le48\bigl(F(V_T)+F(H)\bigr)
   =48\sum_{t=1}^T\int_{V_{t-1}}^{V_t}F'(s)\,ds+48H\lambda(H)\\
  &\le1632\widetilde V_T+48H\lambda(H),\\
  \left(\sqrt{2F(V_T+H)}+C\sqrt{V_T+\bar D^2}\right)^2
  &\le4F(V_T+H)+2C^2(V_T+\bar D^2)
  \le(6528+2C^2)\widetilde V_T+(192+C^2/2)H\lambda(H)\\
  &\le1024C^2\bigl(\widetilde V_T+H\lambda(H)\bigr).
\end{aligned}
\]
The first line uses monotonicity and the bound on $\lambda(2s)$.
The last two lines use $V_T\le\widetilde V_T$,
$\bar D^2\le H\lambda(H)/4$, and $C\ge3$.
{Taking square roots and using
$H\lambda(H)=\bar D^2\beta(\bar D)$ gives, for $u\ne0$,
\begin{equation}\label{eq:individual-online-regret}
  \Reg_T(u):=\sum_{t=1}^T\innp{g_t}{x_t-u}
  \le\delta+32C\norm{u}
       \sqrt{\sum_{t=1}^T\norm{g_t-h_t}_\ast^2\lambda(V_t)
              +\bar D^2\beta(\bar D)}.
\end{equation}
}
For $u=0$, $\Reg_T(0)=\delta-W_T\le\delta$ by scalar wealth
positivity. Finally, $\widetilde V_T\le V_T\lambda(V_T)$,
and $\lambda$ and $\beta$ contain only logarithmic factors.
Thus \cref{eq:individual-online-regret} implies
\cref{eq:regret_condition}, proving \cref{thm:normed-predictable-regret}.
\end{proof}

\begin{lemma}[Weighted Fenchel-game inequality]
\label{lem:weighted-fenchel-conversion}
\linktoproof{lem:weighted-fenchel-conversion}
Let $f:\R^d\to\R$ be convex and $L_i$-smooth in
$\norm{\cdot}_i$, with $L_i>0$ and minimizer $x^\ast$. Fix $A_0=1$ and
$x_0=\bar x_0=0$. For $t=1,\ldots,T$, let $a_t>0$, choose
$x_t\in\R^d$, and set
\(
  A_t:=A_{t-1}+a_t,
  \bar x_t:=\frac{A_{t-1}\bar x_{t-1}+a_tx_t}{A_t}.
\)
Define
$\mathcal R_T(u):=\sum_{t=1}^Ta_t\innp{\nabla f(\bar x_t)}{x_t-u}$.
Then
\begin{equation}\label{eq:individual-prefix}
\begin{aligned}
  A_T\bigl(f(\bar x_T)-f(x^\ast)\bigr)
  &\le f(0)-f(x^\ast)+\mathcal R_T(x^\ast) -\frac{1}{2L_i}\sum_{t=1}^T A_{t-1} \norm{\nabla f(\bar x_t)-\nabla f(\bar x_{t-1})}_{i,*}^2.
\end{aligned}
\end{equation}
\end{lemma}

This is the weighted Fenchel-game conversion with the negative dual
regret of \citet[Lemma 6]{wang2021noregret}. We give a direct proof for completeness. Note that the norm $\norm{\cdot}_i$ is arbitrary.

\begin{proof}[\linkofproof{lem:weighted-fenchel-conversion}]
For every $u,v\in\R^d$, convexity and smoothness give
\begin{equation}\label{eq:smooth-convex-lower-bound}
  f(v)\ge f(u)+\innp{\nabla f(u)}{v-u}
                +\frac{\norm{\nabla f(v)-\nabla f(u)}_{i,*}^2}{2L_i}.
\end{equation}
To see this, apply the smoothness upper bound to
$z\mapsto f(z)-\innp{\nabla f(u)}{z}$, minimized at $u$, taking
from $v$ a steepest-descent step of length
$\norm{\nabla f(v)-\nabla f(u)}_{i,*}/L_i$.
Using this inequality with $u=\bar x_t$, $v=\bar x_{t-1}$, and
convexity at $\bar x_t$, we obtain
\begin{equation}\label{eq:individual-one-step}
\begin{aligned}
  &A_t\bigl(f(\bar x_t)-f(x^\ast)\bigr)
       -A_{t-1}\bigl(f(\bar x_{t-1})-f(x^\ast)\bigr)\\
  &\quad\circled{1}[\le] a_t\innp{\nabla f(\bar x_t)}{\bar x_t-x^\ast}
       +A_{t-1}\innp{\nabla f(\bar x_t)}{\bar x_t-\bar x_{t-1}}
       -\frac{A_{t-1}}{2L_i}\norm{\nabla f(\bar x_t)-\nabla f(\bar x_{t-1})}_{i,*}^2\\
  &\quad \circled{2}[=]a_t\innp{\nabla f(\bar x_t)}{x_t-x^\ast}
       -\frac{A_{t-1}}{2L_i}\norm{\nabla f(\bar x_t)-\nabla f(\bar x_{t-1})}_{i,*}^2.
\end{aligned}
\end{equation}
Step \circled{1} uses \cref{eq:smooth-convex-lower-bound} and convexity.
Step \circled{2} uses $A_t\bar x_t=A_{t-1}\bar x_{t-1}+a_tx_t$.
Summing over $t=1,\ldots,T$ proves \cref{eq:individual-prefix}.
\end{proof}

\section{Proofs for the accelerated algorithm}
\label{sec:residual-acceptance}

We start with the following fact, which appeared in \citet[Lemma 6]{wang2021noregret} and was stated for one geometry, but it is classical. We include the proof below.

\begin{lemma}[Prescient follow-the-leader negative regret for strongly convex losses]
\label{lem:ftl-plus}
\linktoproof{lem:ftl-plus}
For $T \in {\mathbb N}$, let $a_t > 0$ and $A_t = \sum_{i=1}^t a_i$ for all $t\in[T]$. Let $f: \R^d \to \R$ be convex and $L_i$-smooth in $\norm{\cdot}_i$. Then if $y_t = \nabla f({\bar x_t})$ for an online learning game with losses $\ell_t(y) = a_t (f^\ast(y) - \innp{x_t}{y})$ at time $t$, {where $\bar x_t:=A_t^{-1}\sum_{s=1}^t a_sx_s$,} we have, for any $T \geq 1$:
\[
\begin{aligned}
  \Reg_T^y 
  &\le -\frac1{2L_i} \sum_{t=2}^TA_{t-1}\norm{y_t-y_{t-1}}^2_{i,*} .
\end{aligned}
\]
\end{lemma}

Above, since the algorithm did not depend on any concrete geometry, under \cref{ass:smoothness}, the statement holds simultaneously for the duals of all of these norms.

\begin{proof}[\linkofproof{lem:ftl-plus}]
\begingroup

We prove the statement for general $\mu$-strongly convex losses
$\ell_t^y:Y\to\R$ in a norm $\norm{\cdot}$, where $\mu>0$ and $Y$ is convex.
Prescient follow-the-leader chooses
\[
  y_t\in\argmin_{y\in Y}H_t(y),\qquad
  H_t(y):=\sum_{s=1}^t a_s\ell_s^y(y),\qquad H_0\equiv0,
\]
including the current loss, and we assume these minima are attained.
Its regret satisfies
\[
\begin{aligned}
  \Reg_T^y
  &=\sum_{t=1}^Ta_t\ell_t^y(y_t)-H_T(y_T)
   =\sum_{t=1}^T\bigl(H_t(y_t)-H_{t-1}(y_t)\bigr)-H_T(y_T)\\
  &\circled{1}[=]-\sum_{t=2}^T
       \bigl(H_{t-1}(y_t)-H_{t-1}(y_{t-1})\bigr)
   \circled{2}[\le]-\frac\mu2\sum_{t=2}^T
       A_{t-1}\norm{y_t-y_{t-1}}^2.
\end{aligned}
\]
Step \circled{1} telescopes the cumulative losses.
Step \circled{2} uses $\mu A_{t-1}$-strong convexity of $H_{t-1}$
and its minimality at $y_{t-1}$.

Instantiate this bound with $Y=\operatorname{dom}f^*$,
$\ell_t^y(y)=f^*(y)-\innp{x_t}{y}$, and
$\mu=1/L_i$ in $\norm{\cdot}_{i,*}$.
These losses have the required strong convexity by
smoothness/strong-convexity duality \citep{kakade2009duality},
and their weighted versions $a_t\ell_t^y$ are the losses in the statement.
Moreover, Fenchel equality gives
\[
  \argmin_{y\in\operatorname{dom}f^*}\ H_t(y)
  =\argmin_{y\in\operatorname{dom}f^*}\ 
       A_t\bigl(f^*(y)-\innp{\bar x_t}{y}\bigr)
  =\{\nabla f(\bar x_t)\}.
\]
Thus the stated $y_t$ are exactly the prescient follow-the-leader
predictions, and the general bound gives the claim for every geometry $i$.
\endgroup
\end{proof}

Now, we prove our main theorem on the convergence of the accelerated algorithm. A key mechanism in the algorithm design and analysis is the rollback scheme to ensure that the upper bounds on the residual $D_i$ are valid upper bounds on $\norm{g_t - h_t}_{i, \ast} = a_t\norm{y_t - y_{t-1}}_{i, \ast}$. Our method doubles the $D_i$ that violates the condition of \cref{alg:residual-acceptance} the most multiplicatively, and also ensures that before attempting an iteration, this bound is of a magnitude not much smaller than the previous gradient weighted by $a_t$, which we crucially use in \cref{eq:residual-acceptance-virtual-validity}. Once the bounds are valid, we update the iterates with one step of the accelerated method.

Let $f:\R^d\to\R$ be convex and $L_i$-smooth in $\norm{\cdot}_i$
for every $i\in\Iset=\{1,\ldots,k\}$, with $L_i>0$.
Translate the initial point to $0$ and fix a minimizer $x^\ast$ with
$\norm{x^\ast}_i\le R_i^U$ for known $R_i^U>0$.
Apply \cref{sec:normed-learners} to each geometry, writing
$\mathcal O_i$ and $\Gamma_i,H_i,\lambda_i,\beta_i$ for its learner
and functions. Use common budgets $\delta,D_0>0$ and
continuous $1$-strongly convex regularizers $\psi_i$ on their unit
balls, normalized to have minimum zero. Write
$C_i:=3+\max_{\norm{w}_i\le1}\psi_i(w)$ and
$C_{\max}:=\max_i C_i$.

At iteration $t$, keep the accepted state
$(A_{t-1},\bar x_{t-1},y_{t-1})$ fixed, where
$y_{t-1}=\nabla f(\bar x_{t-1})$, and set
\begin{equation}\label{eq:residual-acceptance-stepsize}
  c_0:=2^{19},\qquad
  r_t:=\frac{1}{c_0C_{\max}^2
    \max_{i\in\Iset}\{\lambda_i(V_{t-1,i}+D_i^2),\beta_i(D_i)\}},
  \qquad a_t:=\sqrt{r_tA_{t-1}}.
\end{equation}
Here $V_{t-1,i}$ contains only accepted squared \residualword{residuals}.
The bounds $D_i$ persist across iterations. A failed hint or \residualword{residual}
test doubles one bound, and the next pass recomputes $r_t,a_t$.
Predictions are computed from the saved learner states only after
every hint passes its test.

We now prove our main theorem, which we restate here.

\acceleratedradiantdissent*

\begin{proof}[\linkofproof{thm:residual-acceptance}]
Set
\(
  E_i:=k\delta+\frac32L_i\norm{x^\ast}_i^2,
\)
On each queried trial, write $x_{t,i}:=\mathcal O_i(D_i,a_ty_{t-1})$,
$x_t:=\sum_i x_{t,i}$, and
$q_{t,i}:=a_t\norm{y_t-y_{t-1}}_{i,*}/D_i$.
In sums over accepted updates, such as $V_{n,i}$,
$\widetilde V_{n,i}$, $S_{n,i}$, and $\mathcal R_n$, variables take
their values at acceptance. In the doubling arguments, variables with
index $t$ refer to the current trial before doubling.
For a prefix of $n$ accepted updates, define
\[
\begin{aligned}
  \widetilde V_{n,i}:=\sum_{t=1}^n
    a_t^2\norm{y_t-y_{t-1}}_{i,*}^2\lambda_i(V_{t,i}),\qquad
  S_{n,i}:=\sum_{t=1}^n A_{t-1}\norm{y_t-y_{t-1}}_{i,*}^2,\qquad
  \mathcal R_n(u)&:=\sum_{t=1}^n a_t\innp{y_t}{x_t-u}.
\end{aligned}
\]
On accepted updates, the \residualword{residual} test in \cref{line:residual_test} along with
\cref{eq:residual-acceptance-stepsize} give
\begin{equation}\label{eq:residual-acceptance-prefix-variance}
\begin{aligned}
  r_t\lambda_i(V_{t,i})
  &\le r_t\lambda_i(V_{t-1,i}+D_i^2)
    \le\frac1{c_0C_{\max}^2}, \quad\text{and hence}\quad
    \widetilde V_{n,i}&\le\frac{S_{n,i}}{c_0C_{\max}^2} \leq \frac{S_{n,i}}{ 512 \cdot 2 C_i^2}.
\end{aligned}
\end{equation}
In the first inequality above, $D_i$ is the bound used at acceptance.
For any current bounds, which are at least all preceding supplied
bounds, we obtain
\begin{equation}\label{eq:residual-acceptance-energy}
\begin{aligned}
  A_n\bigl(f(\bar x_n)-f(x^\ast)\bigr)
  &\circled{1}[\le]f(0)-f(x^\ast)+\mathcal R_n(x^\ast)
                          -\frac{S_{n,i}}{2L_i}\\
  &\circled{2}[\le]k\delta+L_i\norm{x^\ast}_i^2
     +32C_i\norm{x^\ast}_i\sqrt{\widetilde V_{n,i}+D_i^2\beta_i(D_i)}
                          -\frac{S_{n,i}}{2L_i}\\
  &\circled{3}[\le]E_i+\frac{512C_i^2}{L_i}D_i^2\beta_i(D_i).
\end{aligned}
\end{equation}
    Step \circled{1} is \cref{lem:weighted-fenchel-conversion}. Alternatively, it can be deduced from the Fenchel game reduction \cref{eq:fenchel-conversion} and \cref{lem:ftl-plus}.
For \circled{2}, apply \cref{eq:individual-online-regret}, comparing learner
$i$ to $x^\ast$ and the others to zero, and use
$f(0)-f(x^\ast)\le L_i\norm{x^\ast}_i^2$.
Step \circled{3} is Young's inequality with coefficient $L_i/2$ on
$\norm{x^\ast}_i^2$ and then
    \cref{eq:residual-acceptance-prefix-variance} to cancel the $\widetilde V_{n,i}$ term. The same inequality holds for $n=0$.

\paragraph{Doubling before a gradient query (\cref{line:residual-acceptance-hint}).}
Let $i$ be the geometry whose bound is doubled at
\cref{line:residual-acceptance-hint}.
The saved state has $t-1$ accepted updates. Thus
\[
    \frac{c_0}{16}C_{\max}^2 \beta_i(D_i)D_i^2 \leq \frac{D_i^2}{16r_t}
  <A_{t-1}\norm{y_{t-1}}_{i,*}^2
  \circled{1}[\le]2L_iA_{t-1}\bigl(f(\bar x_{t-1})-f(x^\ast)\bigr)
  \circled{2}[\le]2L_iE_i+1024C_i^2D_i^2\beta_i(D_i).
\]
The strict inequality uses the hint test in
\cref{line:if_for_gradient_too_large} and $a_t^2=r_tA_{t-1}$ from
\cref{eq:residual-acceptance-stepsize}. Step \circled{1} follows from
\cref{eq:smooth-convex-lower-bound} with $u=x^\ast$.
Step \circled{2} applies \cref{eq:residual-acceptance-energy} to the
saved state. Thus, reorganizing:
\begin{equation}\label{eq:residual-acceptance-hint-bound}
    D_i^2\beta_i(D_i)\le \frac{2L_iE_i}{(c_0/16-1024)C_{\max}^2}.
\end{equation}
So we have a bound on how much each $D_i$ can grow due to \cref{line:residual-acceptance-hint}. This part of the algorithm does not require computing new gradients.

\paragraph{Doubling after a rejected gradient query (\cref{line:residual-acceptance-residual}).}
Passing the hint test in \cref{line:if_for_gradient_too_large}
ensures $a_t\norm{y_{t-1}}_{j,*}\le D_j/4$ for every $j$ before
the gradient is queried.
Let $q_t:=\max_jq_{t,j}>1$, $i=i_t\in\argmax_jq_{t,j}$, and
$\theta_t:=1/(2q_t)$. For the analysis, imagine we append the loss
$\theta_t a_ty_t$ to the accepted history in a fictitious play, keeping the actual hint
$a_ty_{t-1}$ and predictions $x_{t,j}$.
This artificial online loss satisfies the \residualword{residual} bound
in every geometry:
\begin{equation}\label{eq:residual-acceptance-virtual-validity}
\begin{aligned}
  a_t\norm{\theta_ty_t-y_{t-1}}_{j,*}
  &\circled{1}[\le]\theta_ta_t\norm{y_t-y_{t-1}}_{j,*}
                 +(1-\theta_t)a_t\norm{y_{t-1}}_{j,*}
  \circled{2}[\le]\frac{D_j}{2}+\frac{D_j}{4}\le D_j.
\end{aligned}
\end{equation}
Step \circled{1} is the triangle inequality.
Step \circled{2} uses $\theta_tq_{t,j}\le1/2$ and the hint bound from
\cref{line:if_for_gradient_too_large}.
In the selected geometry $i$:
\begin{equation}\label{eq:residual-acceptance-variation}
  \theta_tA_{t-1}\norm{y_t-y_{t-1}}_{i,*}^2
  =\frac{\theta_tq_t^2D_i^2}{r_t}
  =\frac{q_tD_i^2}{2r_t}>\frac{D_i^2}{2r_t}.
\end{equation}
The equalities use $q_{t,i}=q_t$ and $a_t^2=r_tA_{t-1}$.
The appended weighted variance therefore satisfies
\begin{equation}\label{eq:residual-acceptance-appended-variance}
\begin{aligned}
  \widetilde V'_{t,i}
  &:=\widetilde V_{t-1,i}+a_t^2\norm{\theta_ty_t-y_{t-1}}_{i,*}^2
      \lambda_i\bigl(V_{t-1,i}+a_t^2\norm{\theta_ty_t-y_{t-1}}_{i,*}^2\bigr)\\
  &\circled{1}[\le]\frac{S_{t-1,i}}{c_0C_{\max}^2}
                  +D_i^2\lambda_i(V_{t-1,i}+D_i^2)\\
  &\circled{2}[\le]\frac{S_{t-1,i}
          + 2\theta_t q_{t}^2 D_i^2/r_t}
                         {c_0C_{\max}^2} \\
    &\circled{3}[\le]\frac{2(S_{t-1,i}
          +\theta_tA_{t-1}\norm{y_t-y_{t-1}}_{i,*}^2)}
                         {c_0C_{\max}^2}.
\end{aligned}
\end{equation}
Step \circled{1} uses the bound on the appended \residualword{residual} in
\cref{eq:residual-acceptance-virtual-validity}, monotonicity of
$\lambda_i$, and \cref{eq:residual-acceptance-prefix-variance}.
For \circled{2} we use $\lambda_i(V_{t-1,i}+D_i^2)\le1/(r_tc_0C_{\max}^2)$ from \cref{eq:residual-acceptance-stepsize} and $2\theta_t q_{t}^2 = q_t > 1$.
Finally \circled{3} uses the definition of $q_t = q_{t,i}$,
$a_t^2 = r_t A_{t-1}$, and also $S_{t-1, i} \geq 0$.
Now, multiply \cref{eq:individual-one-step} for the actual queried point
by $\theta_t$ and add \cref{eq:individual-prefix} for $t-1$ updates.
The resulting linear term is the regret on the accepted history
followed by the loss $\theta_ta_ty_t$, which is valid by
\cref{eq:residual-acceptance-virtual-validity}. Consequently,
\[
\begin{aligned}
  0&\le(1-\theta_t)A_{t-1}\bigl(f(\bar x_{t-1})-f(x^\ast)\bigr)
       +\theta_t(A_{t-1}+a_t)\bigl(f(\bar x_t)-f(x^\ast)\bigr)\\
   &\circled{1}[\le]E_i+\frac{512C_i^2}{L_i}
         \bigl(\widetilde V'_{t,i}+D_i^2\beta_i(D_i)\bigr)
       -\frac{S_{t-1,i}+\theta_tA_{t-1}\norm{y_t-y_{t-1}}_{i,*}^2}{2L_i}\\
   &\circled{2}[\le]E_i+\frac{512C_i^2}{L_i}D_i^2\beta_i(D_i)
       -\frac{S_{t-1,i}+\theta_tA_{t-1}\norm{y_t-y_{t-1}}_{i,*}^2}{4L_i}\\
   &\circled{3}[\le]E_i+\frac{512C_i^2}{L_i}D_i^2\beta_i(D_i)
       -\frac{D_i^2}{8r_tL_i}.
\end{aligned}
\]
Step \circled{1} applies \cref{eq:individual-online-regret},
and Young's inequality as in \cref{eq:residual-acceptance-energy}.
Step \circled{2} uses \cref{eq:residual-acceptance-appended-variance} and
$1024/c_0\le1/4$. Step \circled{3} uses
\cref{eq:residual-acceptance-variation} and $S_{t-1,i}\ge0$.
The inequality above along with the stepsize bound in \cref{eq:residual-acceptance-stepsize} gives, after reorganizing
\begin{equation}\label{eq:residual-acceptance-residual-bound}
    D_i^2\beta_i(D_i)\le \frac{L_iE_i}{(c_0/8-512)C_{\max}^2}.
\end{equation}
All quantities in this argument belong to variables before the bound is doubled. This also bounds how many doublings can occur as a consequence of \cref{line:residual-acceptance-residual}.

\paragraph{Bounds on doublings and convergence.}
The definitions in \cref{sec:normed-learners} give
$\Gamma_i(2D)\le2\Gamma_i(D)$ and
$\lambda_i(8s)\le\lambda_i(s)+33\log8\le70\lambda_i(s)$.
Hence $H_i(2D)\le8H_i(D)$ and
$(2D)^2\beta_i(2D)\le560D^2\beta_i(D)$.
By \cref{eq:residual-acceptance-hint-bound,eq:residual-acceptance-residual-bound},
the value just after either doubling satisfies
\[
  (2D_i)^2\beta_i(2D_i)
  \le\frac{L_iE_i}{C_{\max}^2}
     \max\left\{\frac{1120}{c_0/16-1024},\frac{560}{c_0/8-512}\right\}
  \le\frac{L_iE_i}{16C_{\max}^2}.
\]
Here $D_i$ denotes the value before doubling. Including the initial
bound $D_0$ we conclude, using $\beta_i \geq 1$ by \cref{sec:normed-learners}, the previous bound, and the initial value $D_0$ that
\begin{equation}\label{eq:residual-acceptance-envelope}
  D_i^2\beta_i(D_i)\le D_0^2\beta_i(D_0)
                    +\frac{L_iE_i}{16C_{\max}^2}, \qquad
  D_i\le \max\left\{D_0,\frac{\sqrt{L_iE_i}}{C_{\max}}\right\} =: M_i.
\end{equation}
Thus there are at most $\sum_i\lceil\log_2(M_i/D_0)\rceil$ doublings.
Every unsuccessful pass doubles one bound by
\cref{line:residual-acceptance-hint,line:residual-acceptance-residual},
so every while loop terminates. Each accepted or rejected
queried trial uses one shared gradient. Hence the total number of gradients computed is  at most \( 1+T+\sum_{i\in\Iset}\left\lceil\log_2\frac{M_i}{D_0}\right\rceil = \bigotilde{T + k}.
\)

\paragraph{Accelerated convergence.} Substituting \cref{eq:residual-acceptance-envelope} into
\cref{eq:residual-acceptance-energy} gives
\[
  A_n\bigl(f(\bar x_n)-f(x^\ast)\bigr)
  \le33E_i+\frac{512C_i^2}{L_i}D_0^2\beta_i(D_0).
\]
By \cref{line:residual_test,eq:residual-acceptance-envelope}, 
$V_{t-1,i}+D_i^2\le tM_i^2\le(T+1)M_i^2$ whenever $t\le T$,
including rejected trials. Monotonicity in
\cref{eq:residual-acceptance-stepsize} yields
\[
  \frac1{r_T}\le c_0C_{\max}^2\max_{i\in\Iset}
       \{\lambda_i((T+1)M_i^2),\beta_i(M_i)\}.
\]
On accepted updates,
\[
  \sqrt{A_t}-\sqrt{A_{t-1}}
  =\frac{\sqrt{r_t}}{\sqrt{1+\sqrt{r_t/A_{t-1}}}+1}
  \circled{1}[\ge]\frac{\sqrt{r_t}}3
  \circled{2}[\ge]\frac{\sqrt{r_T}}3.
\]
Step \circled{1} uses $r_t\le1\le A_{t-1}$ from
\cref{eq:residual-acceptance-stepsize} and the initialization in
\cref{alg:residual-acceptance}.
Step \circled{2} uses monotonicity of $r_t$.
Summing gives $A_T\ge T^2r_T/9$, and hence
\[
  f(\bar x_T)-f(x^\ast)
  \le\frac9{T^2r_T}\min_{i\in\Iset}\left\{
    33k\delta+\frac{99}{2}L_i\norm{x^\ast}_i^2
    +\frac{512C_i^2D_0^2\beta_i(D_0)}{L_i}\right\}.
\]
The bounds on $1/r_T$ and the number of queries contain $M_i$ only
inside logarithms. The functions $\lambda_i,\beta_i$ also depend on
$R_i^U$ only logarithmically. This proves the theorem.
\end{proof}

\clearpage
\begingroup
\section{Experimental details and additional results}\label{sec:experiments-details}

In this section, we give more details about the experiments in \cref{sec:experiments}, and we show the results for the unaccelerated methods and for logistic regression. The code to reproduce all of the experiments is attached with this paper. All runs use the $\ell_1$ and $\ell_2$ norms, dimension $d=10^5$, initial point $x_0=0$, and a budget of $3{,}000$ gradient computations per method. The count includes every gradient discarded on a rollback of \cref{alg:residual-acceptance}. We report the relative objective gap $(f(x)-f(x^\ast))/(f(x_0)-f(x^\ast))$ of the current output of each method. Below, we write $R_i:=\norm{x_0-x^\ast}_i$.

\paragraph{Quadratic instances.}
For $f(x)=\frac12(x-x^\ast)^\top H(x-x^\ast)$ with $H$ positive definite, the tight smoothness constants are $L_2=\lambda_{\max}(H)$ and $L_1=\max_j H_{jj}$, since the maximum of $v^\top Hv$ over the $\ell_1$ unit ball is attained at a signed coordinate vector. The Hessians of both instances can be applied in $O(d)$ time and memory.

In the $\ell_2$-benign instance, $H=\operatorname{diag}((j/d)^2)_{j=1}^d$ and $x^\ast=\mathbf 1/\sqrt d$. Here $L_1=L_2=1$, $R_1=\sqrt d$ and $R_2=1$, so that $L_1R_1^2=d$ and $L_2R_2^2=1$. The range of curvatures gives gradient descent a range of time scales, while $\ell_1$ steepest descent, which is greedy coordinate descent, can change at most one of the $d$ nonzero coordinates of $x^\ast$ per gradient.

In the $\ell_1$-benign instance, $H=\operatorname{diag}(b)+\mathbf 1\mathbf 1^\top$, with $b_j$ evenly spaced from $1/20$ to $1$, and $x^\ast_j=(-1)^{j-1}j^{-3/2}$. This instance is a variant of the second function in \cref{ex:geometry-preferences}. The rank-one term adds a dense direction of curvature $d$ while increasing each diagonal entry by one. Thus, $L_1=2$ and $d+1/20\le L_2\le d+1$. The decay of $x^\ast$ gives $R_1\le 3$ and $1\le R_2^2\le 3/2$ by integral comparison. Consequently, $L_1R_1^2\le 18$ and $L_2R_2^2=\Theta(d)$.

\paragraph{Logistic regression instances.}
We also use $f(x)=\frac1n\sum_{i=1}^n\phi(y_ia_i^\top x)$, with $\phi(u)=\log(1+e^{-u})$ and labels $y_i\in\{-1,1\}$. Let $A$ be the matrix with rows $a_i^\top$. Since $\phi''\le1/4$ with equality at zero, we have $0\preceq\nabla^2 f(x)\preceq G:=A^\top A/(4n)$, with equality at $x=0$. The tight smoothness constants are thus $L_1=\max_j G_{jj}$ and $L_2=\lambda_{\max}(G)$. We construct datasets with a known minimizer $x^\ast$ as follows. We orient each base feature $b$ so that $u=b^\top x^\ast\ge0$, and we include the examples $(b,+1)$ and $(tb,-1)$, where $t\in(0,1]$ is the unique solution of $t\sigma(tu)=\sigma(-u)$ and $\sigma$ is the logistic sigmoid. This choice cancels the gradient of the pair at $x^\ast$. The base features span $\R^d$, so $x^\ast$ is the unique minimizer. Scaling by $t$ preserves the norm bounds on the features below.

In the $\ell_2$-benign instance, the base features are $\tau_j e_j$ for $j\in[d]$, where the amplitudes $\tau_j$ are a random permutation of $\{j/d\}_{j=1}^d$, and $x^\ast_j=\pm2$ with random signs. The features have $\ell_2$ norm at most one, and we have $n=2d$ examples. The matrix $G$ is diagonal, so $L_1=L_2=\max_j\tau_j^2(1+t_j^2)/(8d)$, while $R_1^2=4d^2$ and $R_2^2=4d$. Thus, $L_2R_2^2\le1$ and $L_1R_1^2/(L_2R_2^2)=d$.

In the $\ell_1$-benign instance, we take the first $d$ columns of the $\pm1$ Walsh-Hadamard matrix of order $m=2^{\lceil\log_2 d\rceil}$ and we multiply column $j$ by $v_j=\pm\sqrt{w_j}$, with random signs and with $w_j$ a random permutation of the evenly spaced grid from $1/20$ to $1$. The base features are the $m$ rows of the resulting matrix together with $m$ copies of its first row, which yields a stiff dense direction. All features have $\ell_\infty$ norm at most one, and we have $n=4m$ examples. We set $x^\ast$ to be a signed coordinate vector of magnitude $3$ at a coordinate with smallest $w_j$. The base margins have equal magnitude, which gives a common $t$ and $G=c(\operatorname{diag}(w)+vv^\top)$ for $c=(1+t^2)/16$. Thus, $L_1=2c$, $L_2\ge c\sum_j w_j$, and $R_1=R_2=3$, so the ratio $L_2R_2^2/(L_1R_1^2)$ grows linearly with $d$. The Walsh transform can be applied in $O(d\log d)$ time.

\cref{tab:experiments-geometry} shows the values of $L_iR_i^2$ in all of our instances.

\begin{table}[ht]
\centering
\begin{tabular}{lrr}
\toprule
Instance & $L_1R_1^2$ & $L_2R_2^2$ \\
\midrule
Quadratic, $\ell_2$-benign & $1\cdot 10^{5}$ & $1$ \\
Quadratic, $\ell_1$-benign & $13.58$ & $1.202\cdot 10^{5}$ \\
Logistic, $\ell_2$-benign & $5.198\cdot 10^{4}$ & $0.5198$ \\
Logistic, $\ell_1$-benign & $1.49$ & $3.91\cdot 10^{4}$ \\
\bottomrule
\end{tabular}
\caption{Values of $L_iR_i^2$ for $i\in\{1,2\}$ in each instance.}
\label{tab:experiments-geometry}
\end{table}

\paragraph{Unaccelerated methods.}
Given $g=\nabla f(x)$ and a smoothness estimate $\widehat L$, gradient descent ($\ell_2$ steepest descent) uses the step $s=x-g/\widehat L$, while greedy coordinate descent ($\ell_1$ steepest descent) uses $s=x-g_je_j/\widehat L$ for $j\in\argmax_i\abs{g_i}$. Each method tests whether $f(s)\le f(x)-\norm{g}_\ast^2/(2\widehat L)$, and doubles $\widehat L$ on failure. We compare these methods with \cref{alg:steepest-backtracking} for the two norms. All of these methods start with smoothness estimates $2^{-10}$ for the quadratic instances and $2^{-10}/d$ for the logistic instances, which are below the smoothness constants.

\paragraph{Accelerated methods.}
For each norm, we use the AGD method of \citet[Section 4]{allenzhu2017linearcoupling}. At iteration $k$, the query point is $(1-\tau_k)y_k+\tau_k z_k$ with $\tau_k=2/(k+2)$, where $y_k$ is the output and $z_k$ is the mirror descent iterate. We backtrack on the steepest descent step from the query point using the same test as above, with the same initial estimates, and then the mirror step uses the step size $(k+2)/(2\widehat L)$ with the accepted $\widehat L$. The $\ell_2$ regularizer is $\norm{x}_2^2/2$. For $\ell_1$, we use $\psi(x)=c\norm{x}_p^2/2$ with $p=1+1/\log d$ and $c=d^{2-2/p}/(p-1)$, which is $1$-strongly convex with respect to $\norm{\cdot}_1$ by norm equivalence. \cref{alg:residual-acceptance} uses these regularizers on the corresponding unit balls for the learners in \cref{sec:normed-learners}, and \cref{alg:predictable-residual-bound-betting} for scalar betting. The update of the $\ell_1$ learner reduces to a scalar equation when the unit ball constraint is active, which we solve by bisection. We use $\delta=1$ and $D_0=10^{-9}$, and the radius bounds $(R_1^U,R_2^U)$ are $(4\sqrt d,4)$ for the quadratic instances and $(4d,4\sqrt d)$ for the logistic instances. We use constants that are less conservative than the ones in our proofs: we set $c_0C_{\max}^2=1$ in \cref{eq:residual-acceptance-stepsize}, $\Gamma_i\equiv1$, we use exponent $1$ instead of $32$ on $s/H_0$ in $\lambda_i(s)$, and we use threshold $D_i$ instead of $D_i/4$ in \cref{line:if_for_gradient_too_large} of \cref{alg:residual-acceptance}.

\paragraph{Results.}
\cref{tab:experiments-final} shows the final relative objective gaps of all methods, and \cref{fig:experiments-quadratic-unacc,fig:experiments-logistic-acc,fig:experiments-logistic-unacc} show the remaining convergence plots. In the plots, the horizontal axis is linear up to $10$ gradients and logarithmic thereafter. The results show the same behavior as in \cref{sec:experiments}. The methods using the unfavorable geometry make little progress, while our radiant dissent algorithms closely follow the method using the favorable geometry, without knowing which geometry is favorable. In the logistic $\ell_1$-benign instance, \cref{alg:residual-acceptance} even reaches a smaller gap than AGD in the $\ell_1$ geometry. In the $\ell_2$-benign instances, \cref{alg:steepest-backtracking} reaches the same final gap as gradient descent.

\begin{table}[ht]
\centering
\begin{tabular}{llrrr}
\toprule
Instance & Methods & $\ell_1$ method & $\ell_2$ method & Radiant Dissent \\
\midrule
Quadratic, $\ell_2$-benign & Unaccelerated & $0.913$ & $2.86\cdot 10^{-6}$ & $2.86\cdot 10^{-6}$ \\
Quadratic, $\ell_1$-benign & Unaccelerated & $2.26\cdot 10^{-5}$ & $0.0929$ & $3.54\cdot 10^{-5}$ \\
Logistic, $\ell_2$-benign & Unaccelerated & $0.933$ & $2.35\cdot 10^{-6}$ & $2.35\cdot 10^{-6}$ \\
Logistic, $\ell_1$-benign & Unaccelerated & $1.68\cdot 10^{-26}$ & $0.498$ & $3.16\cdot 10^{-15}$ \\
\midrule
Quadratic, $\ell_2$-benign & Accelerated & $0.219$ & $6.18\cdot 10^{-10}$ & $1.14\cdot 10^{-8}$ \\
Quadratic, $\ell_1$-benign & Accelerated & $7.39\cdot 10^{-6}$ & $0.0367$ & $2.12\cdot 10^{-5}$ \\
Logistic, $\ell_2$-benign & Accelerated & $0.275$ & $4.99\cdot 10^{-10}$ & $4.32\cdot 10^{-9}$ \\
Logistic, $\ell_1$-benign & Accelerated & $5.43\cdot 10^{-10}$ & $0.0661$ & $1.02\cdot 10^{-10}$ \\
\bottomrule
\end{tabular}
\caption{Relative objective gaps after $3{,}000$ gradient computations. The unaccelerated methods are greedy coordinate descent ($\ell_1$), gradient descent ($\ell_2$), and \cref{alg:steepest-backtracking}. The accelerated methods are AGD ($\ell_1$), AGD ($\ell_2$), and \cref{alg:residual-acceptance}.}
\label{tab:experiments-final}
\end{table}

\begin{figure}[ht]
\centering
\includegraphics[width=0.49\textwidth]{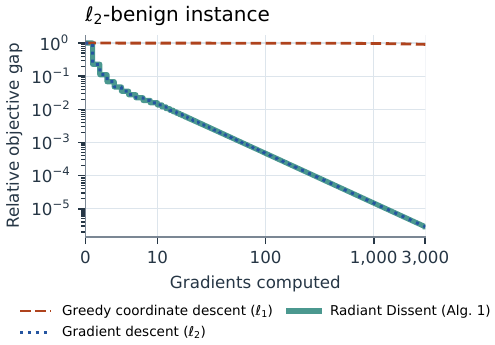}\hfill
\includegraphics[width=0.49\textwidth]{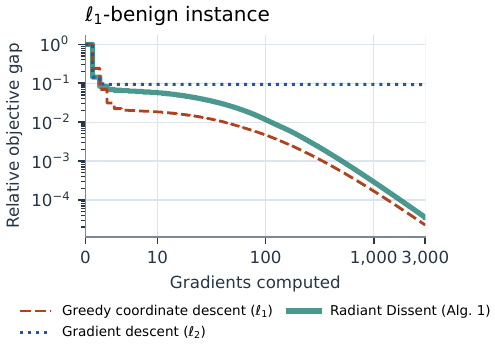}
\caption{Relative objective gap of the unaccelerated methods on the quadratic instances.}
\label{fig:experiments-quadratic-unacc}
\end{figure}

\begin{figure}[ht]
\centering
\includegraphics[width=0.49\textwidth]{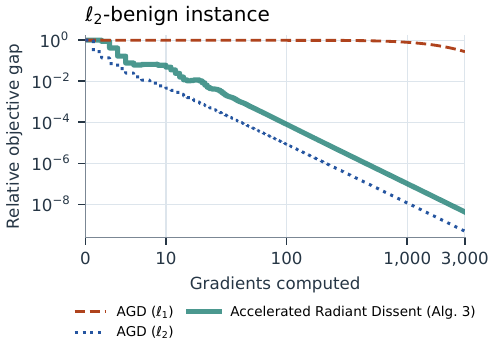}\hfill
\includegraphics[width=0.49\textwidth]{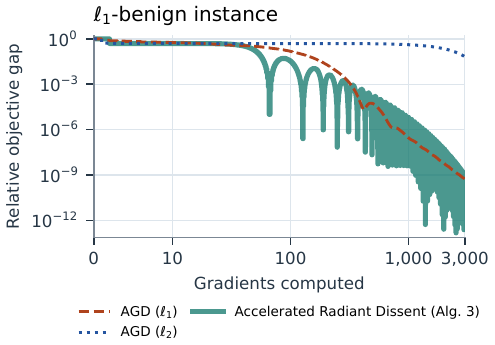}
\caption{Relative objective gap of the accelerated methods on the logistic regression instances. Although the loss oscillates, the best point visited up to each iteration even outperforms the baseline.}
\label{fig:experiments-logistic-acc}
\end{figure}

\begin{figure}[ht]
\centering
\includegraphics[width=0.49\textwidth]{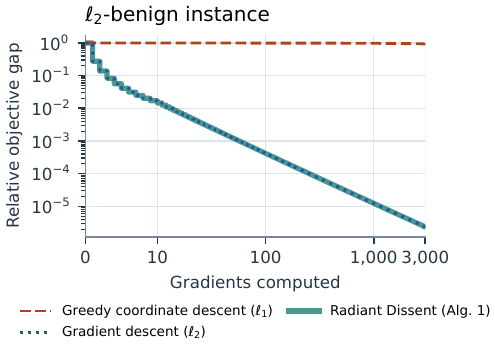}\hfill
\includegraphics[width=0.49\textwidth]{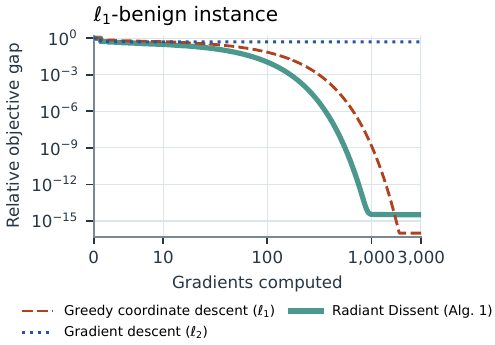}
\caption{Relative objective gap of the unaccelerated methods on the logistic regression instances.}
\label{fig:experiments-logistic-unacc}
\end{figure}
\endgroup

\end{document}